\documentclass[11pt]{amsart}
\ifdefined\XeTeXversion\PassOptionsToPackage{no-math}{fontspec}\fi
\IfFileExists{ot2enc.def}{\usepackage[OT2,T1]{fontenc}}{\usepackage[T1]{fontenc}}
\usepackage[numbers,sort]{natbib}
\IfFileExists{kotex.sty}{\usepackage{kotex}}{}
\usepackage{amsmath,amsfonts,amsthm,amssymb,mathrsfs,
amsxtra,amscd,color,latexsym,paralist,verbatim,graphicx}
\IfFileExists{bbm.sty}{\usepackage{bbm}}{}
\usepackage[hmargin=2.5cm,vmargin=3.5cm]{geometry}
\IfFileExists{ulem.sty}{\usepackage[normalem]{ulem}}{}
\IfFileExists{soul.sty}{\usepackage{soul}}{}
\usepackage{placeins}
\ifdefined\XeTeXversion\else\usepackage[utf8]{inputenc}\fi
\usepackage[T1]{fontenc}
\usepackage{float}
\usepackage{booktabs}
\usepackage{caption}
\usepackage{url}
\usepackage{needspace}
\usepackage[hidelinks,bookmarksnumbered=true,unicode,hypertexnames=false]{hyperref}
\hypersetup{pdftitle={Newman's conjecture for the partition function modulo integers relatively prime to 6}}
\allowdisplaybreaks[1]
\IfFileExists{ot2enc.def}{%
  \DeclareSymbolFont{cyrletters}{OT2}{wncyr}{m}{n}
  \DeclareMathSymbol{\Sha}{\mathalpha}{cyrletters}{"58}%
}{}

\title[Newman's conjecture for the partition function]{Newman's conjecture for the partition function modulo integers relatively prime to 6}

\author{Dohoon Choi}
\address{\resizebox{\dimexpr\linewidth-\parindent\relax}{!}{Department of Mathematics, Korea University, 145 Anam-ro, Seongbuk-gu, Seoul 02841, Republic of Korea}}
\email{dohoonchoi@korea.ac.kr}

\thanks{Key words and phrases: Partition function, Newman's conjecture, Shimura lift, Galois representations}
\thanks{2020 Mathematics Subject Classification: 11P83, 11F33, 11F80}

\begin{document}

\begin{abstract}
Newman conjectured that for every positive integer $M$, each residue class modulo $M$ occurs infinitely often among the values of the partition function $p(n)$.
We prove this conjecture for all $M$ relatively prime to~$6$.
More precisely, for each such $M$ and each integer $r$, we have
\[
\#\{1\leq n\leq X : p(n)\equiv r\pmod M\}\gg_M\frac{\sqrt{X}}{\log X}
\]
as $X\to\infty$.
\end{abstract}
\maketitle

\newcommand{\ZZ}{\mathbb{Z}}
\newcommand{\NN}{\mathbb{N}}
\newcommand{\QQ}{\mathbb{Q}}
\newcommand{\RR}{\mathbb{R}}
\newcommand{\CC}{\mathbb{C}}
\newcommand{\FF}{\mathbb{F}}
\newcommand{\pp}{\mathfrak{p}}
\newcommand{\mm}{\mathfrak{m}}
\newcommand{\forsome}{\text{ for some }}
\newcommand{\Or}{\text{ or }}
\newcommand{\suchthat}{\text{ such that }}
\newcommand{\foral}{\text{ for all }}
\newcommand{\tr}{\operatorname{tr}}
\newcommand{\Frob}{\operatorname{Frob}}
\newcommand{\id}{\operatorname{id}}
\newcommand{\dom}{\operatorname{dom}}
\newcommand{\Hom}{\operatorname{Hom}}
\newcommand{\im}{\operatorname{im}}
\newcommand{\SL}{\operatorname{SL}}
\newcommand{\GL}{\operatorname{GL}}
\newcommand{\GG}{\operatorname{G}}
\newcommand{\ord}{\operatorname{ord}}
\newcommand{\Gal}{\operatorname{Gal}}
\newcommand{\old}{\operatorname{old}}
\newcommand{\new}{\operatorname{new}}
\newcommand{\1}{\text{i) }}
\newcommand{\2}{\text{ii) }}
\newcommand{\3}{\text{iii) }}
\newcommand{\4}{\text{iv) }}
\newcommand{\5}{\text{v) }}
\newcommand{\6}{\text{vi) }}
\newcommand{\7}{\text{vii) }}
\newcommand{\8}{\text{viii) }}
\newcommand{\9}{\text{ix) }}
\newcommand{\ten}{\text{x) }}
\theoremstyle{definition}
\newtheorem{theorem}{Theorem}[section]
\newtheorem{definition}{theorem}[section]
\newtheorem{proposition}[theorem]{Proposition}
\newtheorem{lemma}[theorem]{Lemma}
\newtheorem{remark}[theorem]{Remark}
\newtheorem{corollary}[theorem]{Corollary}
\newtheorem{example}{theorem}[section]
\newtheorem{conjecture}[theorem]{Conjecture}
\numberwithin{equation}{section}

\newcommand{\multilinecolor}[2]{{\leavevmode\color{#1}#2}}

\newcommand{\End}{\operatorname{End}}
\newcommand{\OK}{\mathcal O_K}
\newcommand{\eps}{\varepsilon}
\newcommand{\Shlift}{\mathrm{Sh}}
\newcommand{\leg}[2]{\left(\frac{#1}{#2}\right)}
\newcommand{\ov}[1]{\overline{#1}}
\newcommand{\Vell}{\mathcal V_\ell}
\newcommand{\newspace}{\mathrm{new}}
\newcommand{\act}{\,\vert\,}
\section{Introduction}\label{sec:intro}

Let $p(n)$ denote the number of partitions of $n$, and let $p(0)=1$.
In their 1918 paper on the asymptotic formula for $p(n)$, Hardy and Ramanujan~\cite[Table~IV]{HardyRamanujan} included MacMahon's table of values of $p(n)$ for $1\leq n\leq 200$.
An examination of this table led Ramanujan~\cite[Sections~\mbox{1--3}]{Ramanujan19} to conjecture that
\begin{equation}\label{eq:ramanujan}
 p(5n+4)\equiv 0\pmod 5,\quad
 p(7n+5)\equiv 0\pmod 7,\quad
 p(11n+6)\equiv 0\pmod {11}
\end{equation}
for every nonnegative integer $n$.
In 1919, he proved the first two congruences and conjectured analogous congruences modulo powers of $5$, $7$ and $11$.
In March 1919, Ramanujan~\cite{Ramanujan20} stated that
he had found a new method for proving the third congruence.
A proof was first published in 1921~\cite[(4.7)]{Ramanujan}.

In 1957, Newman~\cite[Theorem~2]{Newman57} obtained a congruence
for $p(n)$ modulo $13$.
In 1967, Atkin and O'Brien~\cite[(14) and (15)]{AtkinOBrien}
proved congruences modulo powers of $13$.
In 1968, Atkin~\cite{Atkin68} obtained further congruences
modulo the primes $13$, $17$, $19$, $23$, $29$ and $31$.
In particular, he proved that
\[
 p(11^3\cdot13n+237)\equiv0\pmod{13}
 \qquad(n\geq0).
\]
Erd\H{o}s and Ivi\'{c} conjectured that for infinitely many
primes $\ell$ there exists a positive integer $n$ such that
$\ell\mid p(n)$. Schinzel proved their conjecture using an asymptotic formula
for $p(n)$ and a theorem of Tijdeman giving a lower bound
for the gaps between positive integers whose prime factors
all belong to a fixed finite set
(see~\cite[Lemma~2]{ErdosIvic}).
Erd\H{o}s further conjectured that for each prime $\ell$ there is a positive integer $n$ such that $\ell\mid p(n)$ (see~\cite[p.~294]{Ono} for both conjectures).

In 2000, Ono~\cite[Theorem~1]{Ono} proved that for every prime $\ell\geq 5$, the set
\[
 \{n\geq 0:p(n)\equiv 0\pmod\ell\}
\]
contains infinitely many non-nested arithmetic progressions.
Since $p(2)=2$ and $p(3)=3$, Ono's theorem implies the conjecture of Erd\H{o}s (see~\cite[Corollary~2]{Ono}).
Ahlgren~\cite{Ahlgren00} extended Ono's theorem to composite moduli relatively prime to $6$.

In this vein, Newman~\cite{Newman} suggested the following conjecture
concerning arbitrary residue classes modulo any integer $M\geq2$.

\begin{conjecture}[Newman]\label{conj:newman}
For every positive integer $M$ and every integer $r$, the congruence
\[
 p(n)\equiv r\pmod M
\]
has infinitely many positive integer solutions.
\end{conjecture}

Kolberg~\cite[Theorem~1]{Kolberg} proved that $p(n)$ takes both even and odd values infinitely often.
Newman~\cite{Newman} proved the conjecture for $M=2,5$ and $13$.
The case $M=7$ is due to Atkin~\cite{Atkin68} and Kl\o ve~\cite[Corollary to Theorem~11]{Klove}.
Kl\o ve~\cite[Theorem~15]{Klove} also proved the conjecture for $M=17,19,29$ and $31$.

Let $\ell\geq 5$ be prime, and define $\beta_\ell$ by $24\beta_\ell\equiv 1\pmod\ell$ and $1\leq\beta_\ell<\ell$.
Ono~\cite[Theorem~3]{Ono} proved that Newman's conjecture
holds for $M=\ell$ if, for every residue class $r$ modulo
$\ell$, there exists a nonnegative integer $n$ such that
\begin{equation}\label{eq:sequence}
 p(\ell n+\beta_\ell)\equiv r\pmod\ell.
\end{equation}
Using this criterion and explicit computations, together with the
cases $\ell=5,7,11$, Ono~\cite[Corollary~4]{Ono} proved Newman's
conjecture for every prime modulus $\ell$ with $5\leq\ell<1000$.

For $\ell\geq 13$, Bruinier and Ono~\cite[Theorem~4]{BruinierOno} proved that Conjecture~\ref{conj:newman} holds for $M=\ell$ if
\[
 p(\ell n+\beta_\ell)\not\equiv 0\pmod\ell\qquad\text{for some }n\geq 0.
\]
Ramanujan~\cite{Ramanujan20} suggested that, for primes
$\ell\geq5$ and integers $b$ with $0\leq b<\ell$, the only
congruences of the form
\begin{equation}\label{eq:simple}
 p(\ell n+b)\equiv0\pmod\ell\qquad\text{for all }n\geq0
\end{equation}
are those in \eqref{eq:ramanujan}.
Kiming and Olsson~\cite{KimingOlsson92} proved that \eqref{eq:simple} implies $b=\beta_\ell$.
Ahlgren and Boylan~\cite[Theorem~1 and Corollary~2]{AhlgrenBoylan03} proved that no congruence of the form \eqref{eq:simple} exists for $\ell\geq 13$ and deduced Newman's conjecture for all primes $\ell\geq 5$.
In~\cite[Theorem~5]{AhlgrenBoylan05} they proved the conjecture for $M=\ell^j$, where $\ell\geq 5$ is prime and $j\geq 1$.
Choi~\cite[Corollary~1.9]{Choi} proved the following analogue of Newman's
conjecture for a nonconstant weakly holomorphic modular form $f$ of weight
$k\in\tfrac12\ZZ$ on $\Gamma_0(N)$ with real Nebentypus and integral
Fourier coefficients. If $k\notin\ZZ_{>0}\cup\{\tfrac12,\tfrac32\}$,
then for all but finitely many primes $\ell$ and all positive
integers $j$, the Fourier coefficients of $f$ take each value
modulo $\ell^j$ infinitely often.

For a positive integer $d$, let $B_d$ denote the set of positive integers having exactly $d$ distinct prime divisors.
It follows from Choi and Lee~\cite[Theorem~1.2]{ChoiLee25} that, for each fixed $d$, Newman's conjecture holds for almost all $M\in B_d$.
More precisely, if $\mathcal N$ is the set of positive integers $M$ for which
Conjecture~\ref{conj:newman} holds, then
\[
 \lim_{X\to\infty}
 \frac{\#\{M\leq X:M\in B_d\cap\mathcal N\}}
      {\#\{M\leq X:M\in B_d\}}=1.
\]

The following theorem proves Conjecture~\ref{conj:newman}
for every positive integer $M$ satisfying $(M,6)=1$.

\begin{theorem}\label{thm:main}
Let $M$ be a positive integer relatively prime to $6$.
Then for every integer $r$,
\[
 \#\{1\leq n\leq X:p(n)\equiv r\pmod M\}
       \gg_M\frac{\sqrt{X}}{\log X}
\]
as $X\to\infty$.
\end{theorem}

\begin{remark}
The congruences of Ono~\cite[Theorem~1]{Ono} and Ahlgren~\cite{Ahlgren00} imply the stronger lower bound $\gg_M X$ when $r\equiv0\pmod M$.
For $r\not\equiv0\pmod M$, Ahlgren and Boylan~\cite[Theorem~5]{AhlgrenBoylan05} proved the bound in Theorem~\ref{thm:main} for all prime powers $M=\ell^j$, where $\ell\geq5$ is prime and $j\geq1$.
For each fixed $d\geq2$, Choi and Lee~\cite[Theorem~1.2]{ChoiLee25} obtained the same bound for almost all $M\in B_d$.
\end{remark}

\subsection{Outline of the proof}\label{subsec:outline}
The proof of Theorem~\ref{thm:main} consists of four steps.

For each positive integer $m$ relatively prime to $6$, put
$P(m)=p((23m^2+1)/24)$. Let $K=\QQ(\sqrt{-23})$, and let $\ell$
be a prime divisor of $M$. If $\ell$ is inert in $K$, we take $j=0$.
If $\ell$ splits or ramifies in $K$, we let $j$ be an arbitrary
positive integer.

First we use the theta operator to construct a cusp form of
half-integral weight on $\SL_2(\ZZ)$ which is congruent modulo
$\ell^{v_\ell(M)}$ to a suitable subseries of $1/\eta$.
We apply the Shimura lift of Ahlgren, Andersen and
Dicks~\cite[Theorem~1.1]{AAD} for modular forms with the eta
multiplier. Denoting the resulting cusp form by $h_\ell$, we put
\[
 h_{\ell,j}=\eps(\ell)^j(h_\ell\act T_\ell^j),
 \qquad \eps(\ell)=\leg{12}{\ell}.
\]
For $(m,6\ell)=1$, we use M\"obius inversion to express
$P(\ell^jm)$ modulo $\ell^{v_\ell(M)}$ in terms of the Fourier
coefficients of $h_{\ell,j}$.

Next we prove that there is a positive integer $m$ relatively
prime to $6\ell$ such that
\[
 P(\ell^jm)\not\equiv0\pmod\ell.
\]
If $\ell$ is inert in $K$, this follows from $P(1)=1$.
For $\ell=23$, the assertion follows from Ono's
congruence~\eqref{eq:ono}.

Suppose now that $\ell$ splits in $K$. Since
$T_\ell\equiv U_\ell\pmod\ell$, we have
\[
 h_{\ell,j}\equiv
 \eps(\ell)^{j-1}(h_{\ell,1}\act U_\ell^{j-1})
 \pmod\ell.
\]
Using a formula of L\"obrich and
Schwagenscheidt~\cite[Proposition~1.7]{LS}, we relate the reduction
of $h_{\ell,1}$ modulo $\ell$ to two meromorphic modular forms of
weight four. By studying their reductions at supersingular points,
we prove that $h_{\ell,1}\not\equiv0\pmod\ell$ for $\ell\ne13$.
For $\ell=13$, we compute the first Fourier coefficient directly.
We then use the theory of Tate cycles to prove that
$h_{\ell,j}\not\equiv0\pmod\ell$ for every $j\geq1$.
We also show that the first nonzero Fourier coefficient of
$h_{\ell,j}$ modulo $\ell$ has index $n<\ell$. It then follows
from~\eqref{eq:hlj} that there is a divisor $m$ of $n$ such that
$(m,6\ell)=1$ and $P(\ell^jm)\not\equiv0\pmod\ell$.

The integer $m$ obtained above may depend on $\ell$ and $j$ and
need not be relatively prime to $M$. The next step is to find a
value of $P$ relatively prime to $M$. Let $R$ be the product of
the primes dividing $M$ which split or ramify in $K$. Using the
periodicity of Hecke operators modulo prime powers, we choose a
sufficiently large positive even integer $B$ such that for
$(m,6M)=1$ and $j_\ell=v_\ell(R^B)$,
\[
 P(R^Bm)\equiv P(\ell^{j_\ell}m)
 \pmod{\ell^{v_\ell(M)}}\qquad(\ell\mid M).
\]
For primes $q\nmid6M$ with $q\equiv1\pmod{24\cdot23}$, we use the
preceding nonvanishing result and the Galois representations
attached to newforms of level $6$ to give, for each $\ell\mid M$,
a Frobenius condition ensuring that $\ell\nmid P(\ell^{j_\ell}q)$.

The only primes that can ramify in more than one of the
corresponding finite Galois extensions are $2$ and $3$. At each
of these primes, inertia acts unipotently on the $\ell$-adic
representations, so its image in the finite Galois group associated
with $\ell$ is an $\ell$-group. For each fixed $s\in\{2,3\}$,
the orders of these images are pairwise relatively prime as $\ell$
varies. Using this fact and Minkowski's discriminant bound, we
prove the linear disjointness of the Galois extensions in
Lemma~\ref{lem:independence}. Thus, by the Chebotarev density
theorem, there is a single prime $q_0$ satisfying all these
conditions, and hence $(P(R^Bq_0),M)=1$.

Finally, since the M\"obius inversion formula involves the
quadratic character modulo $23$, we treat the $23$-part of
$M$ separately. To this end, we write $M=23^\alpha M'$
with $23\nmid M'$. If $\alpha>0$, our choice of $B$ ensures
that only newforms ordinary at $23$ contribute to
$h_{23,B}$ modulo $23^\alpha$. We choose a prime
$L_0$ by the Chebotarev density theorem and use the Hecke
relations to show that for every $e\geq0$,
\[
 P(R^Bq_0L_0^e)\equiv(2e+1)P(R^Bq_0)\pmod{M'}.
\]
As $e$ varies, we obtain every residue class modulo $M'$ without
changing the value of $P$ modulo $23^\alpha$. If $\alpha>0$,
we use the action of inertia at $23$ on the Galois representations
attached to the ordinary newforms to find two infinite sets of
primes satisfying simultaneous congruence conditions modulo $M'$
and $23^\alpha$. Multiplying the argument of $P$ successively by
distinct primes from these sets leaves its value modulo $M'$
unchanged. Modulo $23^\alpha$ the corresponding multipliers are
a primitive root and a $23$-adic integer of valuation one,
respectively.

Thus for each integer $r$ there is a positive integer $m_r$ such
that $P(m_r)\equiv r\pmod M$. The same congruence holds with
$m_r$ replaced by $m_rQ$ for a positive proportion of the
primes~$Q$. Counting these primes up to a suitable constant
multiple of $\sqrt X$ gives the desired lower bound.

\subsection{Organization of the paper}\label{subsec:organization}
In Section~\ref{sec:lifts}, we recall the Shimura lift for
modular forms with the eta multiplier and prove congruences
for $p(n)$ modulo prime powers.
In Section~\ref{sec:split}, we study the reductions of $F$
and $H$ at supersingular points and prove the injectivity
of $U_\ell$ on $\Vell$ defined in
Section~\ref{ss:U} to establish the nonvanishing result
for split primes.
In Section~\ref{sec:unit}, we prove that there exist a positive
even integer $B$ and a prime $q_0\nmid6M$ such that
$(P(R^Bq_0),M)=1$.
In Section~\ref{sec:finish}, we establish simultaneous Hecke
congruences modulo prime powers and complete the proof of
Theorem~\ref{thm:main}.

\section{Congruences for the partition function modulo prime powers}\label{sec:lifts}

Let $\varphi$ denote Euler's totient function.
We set $p(x)=0$ for $x\notin\ZZ_{\geq0}$.
For a positive integer $m$ and an integer $n$, put
\[
 P(m)=p\left(\frac{23m^2+1}{24}\right),\qquad
 \chi(n)=\leg{-23}{n}=\leg{n}{23},\qquad
 \eps(n)=\leg{12}{n},
\]
where $\leg{\cdot}{\cdot}$ denotes the Kronecker symbol.
If $(m,6)>1$, then $P(m)=\eps(m)=0$.
If $(m,6)=1$, then $\eps(m)=\pm1$.

Fix a prime $\ell\geq5$ and a positive integer $a$.
In this section, we use the Shimura lift and Hecke operators
to construct a family of cusp forms $h_{\ell,j}$ on
$\Gamma_0(6)$ of a common weight depending only on $\ell$
and $a$.
For $j\geq1$ and $(m,6\ell)=1$, we then use M\"obius inversion
to express $P(\ell^jm)$ modulo $\ell^a$ in terms of the Fourier
coefficients of $h_{\ell,j}$.
If $\chi(\ell)=-1$, the same congruence holds for $j=0$.

\subsection{The Shimura lift and Hecke operators}\label{ss:shimura}
For $\operatorname{Im}(z)>0$, let $q=e^{2\pi iz}$ and let
$\eta(z)=q^{1/24}\prod_{n\geq1}(1-q^n)$ denote the Dedekind
eta function.
Euler's generating function for $p(n)$ gives
\begin{equation}\label{eq:eta}
 \frac{1}{\eta(z)}
 =\sum_{s\geq0}p(s)q^{s-1/24}
 =\sum_{n\geq-1}p\left(\frac{n+1}{24}\right)q^{n/24}.
\end{equation}
Thus $P(m)$ is the coefficient of $q^{23m^2/24}$ in $1/\eta(z)$.

Let $\nu_\eta$ denote the multiplier system of $\eta$, so that
\[
 \eta(\gamma z)=\nu_\eta(\gamma)(cz+d)^{1/2}\eta(z)
 \qquad\left(\gamma=\begin{pmatrix}a&b\\ c&d\end{pmatrix}
                       \in\SL_2(\ZZ)\right),
\]
where we define
\[
 \xi^{1/2}=|\xi|^{1/2}e^{i\arg(\xi)/2},
 \qquad -\pi<\arg(\xi)\leq\pi,
\]
for $\xi\in\CC^\times$. For $k\in\frac12\ZZ$, let
$S_k(1,\nu_\eta^r)$ denote the space of cusp forms of weight $k$ on
$\SL_2(\ZZ)$ with multiplier $\nu_\eta^r$. For $w\in\ZZ$, let
$S_w(\Gamma_0(6))$ denote the space of cusp forms of weight $w$ on
$\Gamma_0(6)$ with trivial character, and
$S_w^{\newspace}(\Gamma_0(6))$ denote its new subspace.
We call a modular form \emph{integral} if its Fourier coefficients are integers.
A congruence between two $q$-expansions means that their corresponding Fourier coefficients are congruent.

We recall the following special case of a theorem of Ahlgren, Andersen
and Dicks~\cite[Theorem~1.1]{AAD}. Let $\lambda$ and $r$ be integers with $\lambda\geq2$
and $(r,6)=1$, and let $t$ be a positive squarefree integer. Let
\[
 f(z)=\sum_{n\geq1}b_f(n)q^{n/24}\in S_{\lambda+1/2}(1,\nu_\eta^r).
\]
Then $b_f(n)=0$ unless $n\equiv r\pmod{24}$.
The Shimura lift of $f$ is given by
\begin{equation}\label{eq:aad}
 \Shlift_t(f)=\sum_{n\geq1}
 \left(\sum_{dm=n}\leg{d}{t}d^{\lambda-1}\eps(m)b_f(tm^2)\right)q^n
 \ \in S_{2\lambda}^{\newspace}(\Gamma_0(6)).
\end{equation}
If $\eps(m)\ne0$, then $m^2\equiv1\pmod{24}$. Thus \eqref{eq:aad}
gives $\Shlift_t(f)=0$ unless $t\equiv r\pmod{24}$.

Let $h$ be a (possibly meromorphic) modular form of integral weight
with Fourier expansion \mbox{at infinity}
\[
 h(q)=\sum_{n\geq n_0}a_h(n)q^n,\qquad n_0\in\ZZ.
\]
We set $a_h(x)=0$ if $x\notin\ZZ$ or $x<n_0$.
We use the same notation for formal Laurent series and for
reductions of Fourier expansions.

We let operators act on the right, so that
$h\act AB=(h\act A)\act B$ for operators $A$ and $B$.
Suppose that $h$ has weight $w$ and trivial character on $\Gamma_0(6)$.
For each positive integer $d$ relatively prime to $6$, let $T_d$
denote the Hecke operator of index $d$. Its action on Fourier
coefficients is given by
\begin{equation}\label{eq:hecke}
 a_{h\act T_d}(n)=\sum_{v\mid(d,n)}v^{w-1}a_h(dn/v^2)
 \qquad(n\in\ZZ).
\end{equation}
For holomorphic $h$, this is~\cite[Proposition~3.4.3]{DI}.
For meromorphic $h$, the same formula follows by substituting
the Laurent expansion of $h$ at infinity into the expression
for $h\act T_d$ in~\cite[(3.4.2)]{DI}.
In particular, $T_1$ is the identity, and taking $n=1$
in \eqref{eq:hecke} gives $a_{h\act T_d}(1)=a_h(d)$.

For any positive integers $d$ and $d'$ with $(dd',6)=1$,
the Hecke operators satisfy the relation
\cite[(3.4.3)]{DI}
\[
 T_dT_{d'}=\sum_{v\mid(d,d')}v^{w-1}T_{dd'/v^2}.
\]
Thus $T_d$ and $T_{d'}$ commute. If $(d,d')=1$, then
$T_dT_{d'}=T_{dd'}$.
Consequently, if $d$ has prime factorization
$d=s_1^{e_1}\cdots s_r^{e_r}$, then
\[
 T_d=T_{s_1^{e_1}}\cdots T_{s_r^{e_r}}.
\]

For any prime $s$, define $U_s$ and $V_s$ on $q$-expansions by
\[
 h\act U_s=\sum_{n\in\ZZ}a_h(sn)q^n,\qquad
 h\act V_s=\sum_{n\in\ZZ}a_h(n)q^{sn}.
\]

Now suppose that $s\nmid6$. Taking $d=s$ in
\eqref{eq:hecke}, we obtain
\[
 h\act T_s=h\act U_s+s^{w-1}(h\act V_s).
\]
For each integer $j\geq0$, we write $T_s^j$
for the $j$th power of $T_s$ and $T_{s^j}$ for the Hecke operator
of index $s^j$. Taking $d=s^e$ and $d'=s$ in the above relation,
we obtain
\begin{equation}\label{eq:goodrec}
 T_{s^{e+1}}=T_{s^e}T_s-s^{w-1}T_{s^{e-1}}
 \qquad(e\geq1).
\end{equation}
In particular, $T_s^2=T_{s^2}+s^{w-1}T_1$.

\subsection{Construction of the cusp forms}\label{ss:lift}
To apply the Shimura lift \eqref{eq:aad} with $t=23$, we construct
a single integral cusp form $f$ of half-integral weight satisfying
$b_f(23\ell^{2j}m^2)\equiv P(\ell^jm)\pmod{\ell^a}$ for every
$m\geq1$ and every $j$ in the following proposition.

\begin{proposition}\label{pr:construction}
There exist an integer $\lambda\geq2$ with
$\varphi(\ell^a)\mid(\lambda+1)$ and an integral cusp form
$h_\ell\in S_{2\lambda}^{\newspace}(\Gamma_0(6))$ such that,
for every integer $j\geq1$, the form
\[
 h_{\ell,j}=\eps(\ell)^j(h_\ell\act T_\ell^j)
\]
satisfies
\begin{equation}\label{eq:hlj}
 a_{h_{\ell,j}}(n)\equiv
 \sum_{dm=n}\chi(d)d^{\lambda-1}\eps(m)P(\ell^j m)
 \pmod{\ell^a}\qquad(n\geq1).
\end{equation}
If $\chi(\ell)=-1$, then \eqref{eq:hlj} also holds for $j=0$
with $h_{\ell,0}=h_\ell$.
\end{proposition}

For $\delta\in\{0,-1\}$, let
\[
 \mathcal P_{\ell,\delta}(z)=
 \sum_{\substack{n\geq1\\ \leg{-n}{\ell}=\delta}}
 p\left(\frac{n+1}{24}\right)q^{n/24}.
\]
By~\cite[(2.6)]{AAT}, there is an integral cusp form
$f_\ell\in S_{(\ell-2)/2}(1,\nu_\eta^{-\ell})$ satisfying
\[
 f_\ell(z)\equiv
 \sum_{m\geq1}
 p\left(\frac{\ell m+1}{24}\right)q^{m/24}
 \pmod\ell.
\]
Replacing $z$ by $\ell z$, we obtain
\[
 f_\ell(\ell z) \equiv\sum_{m\geq1}
 p\left(\frac{\ell m+1}{24}\right)q^{\ell m/24}
 =\sum_{\substack{n\geq1\\ \ell\mid n}}
 p\left(\frac{n+1}{24}\right)q^{n/24}
 =\mathcal P_{\ell,0}(z)\pmod\ell.
\]
By~\cite[(2.7)]{AAT}, the series $\mathcal P_{\ell,-1}(z)$
is also congruent modulo~$\ell$ to an integral cusp form.

For $m\geq1$, we have
\[
 \leg{-23\ell^{2j}m^2}{\ell}
 =
 \begin{cases}
  0 & \text{if }j\geq1,\\
  -\leg{m}{\ell}^{2}
  & \text{if }j=0\text{ and }\chi(\ell)=-1.
 \end{cases}
\]
Thus, for every $j$ in Proposition~\ref{pr:construction},
the coefficient of $q^{23\ell^{2j}m^2/24}$ in
$\mathcal P_{\ell,0}+\mathcal P_{\ell,-1}$ is $P(\ell^jm)$.
We therefore seek a single integral cusp form $f$ on
$\SL_2(\ZZ)$ with multiplier $\nu_\eta^{-1}$ such that
\[
 f\equiv\mathcal P_{\ell,0}+\mathcal P_{\ell,-1}
 \pmod{\ell^a}.
\]

To see how quadratic twists can be used to select these terms,
let $\psi_0$ be the principal character modulo~$\ell$ and put
$\psi_\ell(n)=\leg{n}{\ell}$. For a Dirichlet character $\psi$
modulo~$\ell$, the twist of $1/\eta$ by $\psi$ is defined by
\[
 \frac{1}{\eta}\otimes\psi
 =\sum_{n\geq-1}\psi(n)
 p\left(\frac{n+1}{24}\right)q^{n/24}.
\]
Since $\psi_0(n)=\psi_\ell(n)^2$ and
$\psi_\ell(-1)\psi_\ell(n)=\leg{-n}{\ell}$, we have
\[
\begin{aligned}
 \mathcal P_{\ell,0}
 &=\frac{1}{\eta}-\frac{1}{\eta}\otimes\psi_0,\\
 \mathcal P_{\ell,-1}
 &=\frac12\left(
   \frac{1}{\eta}\otimes\psi_0
   -\psi_\ell(-1)\left(\frac{1}{\eta}\otimes\psi_\ell\right)
   \right).
\end{aligned}
\]
Thus, Treneer's method of quadratic twists~\cite{Treneer} can be applied to
construct a cusp form on $\Gamma_0(\ell^2)$ congruent to
$\mathcal P_{\ell,0}+\mathcal P_{\ell,-1}$ modulo~$\ell^a$.
However, in the proof of Theorem~\ref{thm:main}, we need a cusp
form in the new subspace for $\Gamma_0(6)$. To obtain such a form by applying the Shimura
lift \eqref{eq:aad}, we would need an additional argument to lower
the level to one.
We avoid this complication by using the theta operator to
construct the required cusp form of half-integral weight
directly on $\SL_2(\ZZ)$.

Let
\[
 D=-24\Theta=-24q\,\frac{d}{dq}, \text{ and }
 t_0=\frac{\varphi(\ell^a)}{2}
     =\frac{\ell^{a-1}(\ell-1)}{2}.
\]
The congruence \eqref{eq:sign} for $(-n)^{t_0}$ proved below
gives
\[
\begin{aligned}
 D^{t_0}\left(\frac{1}{\eta}\right)
 &\equiv\psi_\ell(-1)
 \left(\frac{1}{\eta}\otimes\psi_\ell\right)
 \pmod{\ell^a},\\
 D^{2t_0}\left(\frac{1}{\eta}\right)
 &\equiv\frac{1}{\eta}\otimes\psi_0
 \pmod{\ell^a}.
\end{aligned}
\]
We now prove Proposition~\ref{pr:construction} by using the
theta operator.

\begin{proof}[Proof of Proposition \ref{pr:construction}]
Since $D^i(q^{-1/24})=q^{-1/24}$ for every $i\geq1$,
the principal part of $1/\eta$ cancels in the difference
\[
 F_i=\frac1\eta-D^i\left(\frac1\eta\right).
\]
The expansion \eqref{eq:eta} gives
\[
 F_i=\sum_{n\geq-1}
   \bigl(1-(-n)^i\bigr)
   p\left(\frac{n+1}{24}\right)q^{n/24}
 =\sum_{n\geq1}
   \bigl(1-(-n)^i\bigr)
   p\left(\frac{n+1}{24}\right)q^{n/24}.
\]
As $p((n+1)/24)=0$ unless $n\equiv-1\pmod{24}$, we obtain
\[
 F_i\in q^{23/24}\ZZ[[q]]
 \qquad(i\geq1).
\]

Let
$R_a=\ZZ/\ell^a\ZZ$. We first show that for every integer $n$,
\begin{equation}\label{eq:sign}
 (-n)^{t_0}\equiv\leg{-n}{\ell}\pmod{\ell^a}.
\end{equation}
If $\ell\mid n$, both sides vanish since $t_0\geq a$.
Suppose that $\ell\nmid n$. By Euler's theorem, we have
\[
 (-n)^{2t_0}\equiv1\pmod{\ell^a}.
\]
Since $\ell$ is odd, the only square roots of $1$ modulo~$\ell^a$
are $\pm1$. Reducing modulo~$\ell$, we have
\[
 (-n)^{t_0}
 =\bigl((-n)^{(\ell-1)/2}\bigr)^{\ell^{a-1}}
 \equiv\leg{-n}{\ell}^{\ell^{a-1}}
 =\leg{-n}{\ell}\pmod\ell.
\]
This proves \eqref{eq:sign}.

Taking $i=t_0$ and $i=2t_0$ in the Fourier expansion of $F_i$
and using \eqref{eq:sign}, we obtain
\[
\begin{aligned}
 F_{t_0}
 &\equiv\mathcal P_{\ell,0}
       +2\mathcal P_{\ell,-1}\pmod{\ell^a},\\
 F_{2t_0}
 &\equiv\mathcal P_{\ell,0}\pmod{\ell^a}.
\end{aligned}
\]
Since $2$ is a unit in $R_a$, adding these two congruences
and dividing by $2$ gives
\begin{equation}\label{eq:sieve}
 \mathcal P_{\ell,0}+\mathcal P_{\ell,-1}
 \equiv\frac{F_{t_0}+F_{2t_0}}2
 \pmod{\ell^a}.
\end{equation}

We next show that the right-hand side of \eqref{eq:sieve},
after multiplication by $\eta$, is congruent modulo~$\ell^a$
to an integral modular form on $\SL_2(\ZZ)$.
Let $M_k(R_a)$ and $S_k(R_a)$ denote the reductions modulo~$\ell^a$
of integral modular forms and cusp forms, respectively, of
weight $k$ on $\SL_2(\ZZ)$. Let
\[
 b=2+2\varphi(\ell^a),\qquad \Delta=\eta^{24}.
\]
By Chen and Kiming~\cite[Theorem~1(i)]{CK} with $N=1$, we have
\[
 \Theta M_k(R_a)\subseteq M_{k+b}(R_a),\qquad
 \Theta S_k(R_a)\subseteq S_{k+b}(R_a).
\]

Recall that for $k\geq12$ we have
\[
 S_k(R_a)=\Delta M_{k-12}(R_a).
\]
To see this, let $H$ be an integral cusp form of weight $k$
on $\SL_2(\ZZ)$. Since $\Delta$ has no zeros in the upper
half-plane and has a simple zero at infinity, $H/\Delta$
is a holomorphic modular form of weight $k-12$.
Moreover, its Fourier coefficients are integers since
$\Delta/q\in1+q\ZZ[[q]]$. The reverse inclusion follows
from the fact that $\Delta$ is an integral cusp form of
weight $12$.

Applying the theta operator to $\Delta$, we obtain
\[
 \Theta\Delta\in S_{12+b}(R_a)=\Delta M_b(R_a).
\]
It follows that the reduction of
\[
 E_2=\frac{\Theta\Delta}{\Delta}
    =1-24\sum_{n\geq1}\sigma_1(n)q^n
\]
belongs to $M_b(R_a)$, where $\sigma_1(n)=\sum_{d\mid n}d$.
Since $\Delta=\eta^{24}$, we also have
\[
 24\Theta\eta=E_2\eta.
\]

For $i\geq0$, let
\[
 G_i=\eta D^i\left(\frac1\eta\right).
\]
Then $G_0=1$ and
\[
G_{i+1}=\eta D\left(\frac{G_i}{\eta}\right)
 =-24\eta\left(
   \frac{\Theta G_i}{\eta}
   -\frac{G_i\Theta\eta}{\eta^2}
   \right)
 =E_2G_i-24\Theta G_i.
\]
If $G_i\in M_{ib}(R_a)$, then
\[
 E_2G_i\in M_{(i+1)b}(R_a),\qquad
 \Theta G_i\in M_{(i+1)b}(R_a).
\]
Thus induction on $i$ gives
\[
 G_i\in M_{ib}(R_a)
 \qquad(i\geq0).
\]

By the definitions of $F_i$ and $G_i$, we have
\[
 \eta F_i=1-G_i.
\]
Thus, we have
\[
 \eta\frac{F_{t_0}+F_{2t_0}}2
 =\frac12\bigl((1-G_{t_0})+(1-G_{2t_0})\bigr)
 =1-\frac{G_{t_0}+G_{2t_0}}2.
\]

As noted by Chen and Kiming~\cite[Section~1]{CK}, we have
the natural inclusion
\[
 M_k(R_a)\subseteq M_{k+\varphi(\ell^a)}(R_a),
\]
which preserves $q$-expansions.
Since $\varphi(\ell^a)=2t_0$ and $b$ is even, we have
\[
 1,\ G_{t_0},\ G_{2t_0}\in M_{2bt_0}(R_a).
\]
It follows from \eqref{eq:sieve} that
\[
 \eta\bigl(\mathcal P_{\ell,0}+\mathcal P_{\ell,-1}\bigr)
 \equiv 1-\frac{G_{t_0}+G_{2t_0}}2
 \pmod{\ell^a}.
\]
Thus
\[
 \eta\bigl(\mathcal P_{\ell,0}+\mathcal P_{\ell,-1}\bigr)
 \in M_{2bt_0}(R_a).
\]

Choose an integral modular form $C$ of weight $2bt_0$ on
$\SL_2(\ZZ)$ such that
\[
 C\equiv
 \eta\bigl(\mathcal P_{\ell,0}+\mathcal P_{\ell,-1}\bigr)
 \pmod{\ell^a}.
\]
For a positive even integer $k$, let $E_k$ denote the normalized Eisenstein series of weight
$k$ on $\SL_2(\ZZ)$. Let us note that
$a_C(0)\equiv0\pmod{\ell^a}$. Replacing $C$ by
$C-a_C(0)E_4^{bt_0/2}$, we may assume that $a_C(0)=0$.
Since $\SL_2(\ZZ)$ has only one cusp, $C$ is a cusp form.

Put
\[
 f=\frac{C}{\eta},\qquad \lambda=2bt_0-1.
\]
Since $\eta$ has no zeros in the complex upper half-plane and $C$
is an integral cusp form, it follows from the expansion
\eqref{eq:eta} of $1/\eta$ that $f$ is an integral cusp form
of weight $2bt_0-1/2=\lambda+1/2$ with multiplier
$\nu_\eta^{-1}$. Moreover,
\[
 f\equiv\mathcal P_{\ell,0}+\mathcal P_{\ell,-1}
 \pmod{\ell^a}.
\]

Let $j$ be as in Proposition~\ref{pr:construction}.
Comparing the coefficients of $q^{23\ell^{2j}m^2/24}$
in the preceding congruence, we obtain
\[
 b_f(23\ell^{2j}m^2)\equiv P(\ell^jm)\pmod{\ell^a}
 \qquad(m\geq1).
\]

Since $t_0\geq a$, we have
\[
 \lambda+1=b\varphi(\ell^a),\qquad
 \lambda-1=2bt_0-2\geq a.
\]
Applying the Shimura lift \eqref{eq:aad} with $r=-1$ and
$t=23$, we obtain an integral cusp form
\[
 h_\ell=\Shlift_{23}(f)
 \in S_{2\lambda}^{\newspace}(\Gamma_0(6)).
\]
Since $\ell\nmid6$, the Hecke operator $T_\ell$ preserves
the new subspace (see~\cite[Section~6.3]{DI}) and
integrality by \eqref{eq:hecke}.

For any integral $h\in S_{2\lambda}(\Gamma_0(6))$, the formula \eqref{eq:hecke} for a Hecke operator gives
\[
 a_{h\act T_\ell}(n)
 =a_h(\ell n)+\ell^{2\lambda-1}a_h(n/\ell)
 \equiv a_h(\ell n)\pmod{\ell^a},
\]
since $2\lambda-1\geq a$.
Iterating this congruence, we obtain
\[
 a_{h_\ell\act T_\ell^j}(n)
 \equiv a_{h_\ell}(\ell^j n)\pmod{\ell^a}.
\]

In the Shimura lift formula \eqref{eq:aad} for
$a_{h_\ell}(\ell^j n)$, the terms with $\ell\mid d$
vanish modulo~$\ell^a$ since $\lambda-1\geq a$.
If $\ell\nmid d$, then $du=\ell^j n$ implies that
$\ell^j\mid u$. Writing $u=\ell^j m$, we obtain $dm=n$.
Thus
\begin{align*}
 a_{h_{\ell,j}}(n)
 &=\eps(\ell)^j a_{h_\ell\act T_\ell^j}(n)\\
 &\equiv\eps(\ell)^j a_{h_\ell}(\ell^j n)\\
 &=\eps(\ell)^j\sum_{du=\ell^j n}
   \chi(d)d^{\lambda-1}\eps(u)b_f(23u^2)\\
 &\equiv\eps(\ell)^j
   \sum_{\substack{dm=n\\\ell\nmid d}}
   \chi(d)d^{\lambda-1}\eps(\ell^j m)
   b_f(23\ell^{2j}m^2)\\
 &\equiv\eps(\ell)^{2j}
   \sum_{\substack{dm=n\\\ell\nmid d}}
   \chi(d)d^{\lambda-1}\eps(m)P(\ell^j m)\\
 &\equiv\sum_{dm=n}
   \chi(d)d^{\lambda-1}\eps(m)P(\ell^j m)
   \pmod{\ell^a}.
\end{align*}
This proves \eqref{eq:hlj}.
\end{proof}

\subsection{M\"obius inversion and Hecke operators}\label{ss:invert}
We keep the notation of Proposition~\ref{pr:construction}. In this subsection the Hecke operators act in weight $2\lambda$.
For each prime $s\nmid6\ell$, put
\[
 c_s=\chi(s)s^{\lambda-1},\quad D_s=s^{2\lambda-1},\quad
 W_{s,e}=T_{s^e}-c_sT_{s^{e-1}}\quad(e\geq0),
\]
where $T_{s^{-1}}$ denotes the zero operator. For $m\geq1$ with $(m,6\ell)=1$, define
\begin{equation}\label{eq:W}
 \mathcal W_m=\prod_{s^e\parallel m}W_{s,e},\qquad
 \mathcal W_1=T_1.
\end{equation}
Here $s^e\parallel m$ means that $s^e\mid m$ and $s^{e+1}\nmid m$,
with $e\geq1$. Since the Hecke operators commute,
$\mathcal W_{mn}=\mathcal W_m\mathcal W_n$ for positive integers $(m,n)=1$ and
$(mn,6\ell)=1$. With the convention $T_{s^{-1}}=0$,
the Hecke relation \eqref{eq:goodrec} gives
\begin{equation}\label{unit:W}
 W_{s,0}=T_1,\quad W_{s,1}=T_s-c_sT_1,\quad
 W_{s,e+1}=W_{s,e}T_s-D_sW_{s,e-1}\quad(e\geq1).
\end{equation}
We now apply M\"obius inversion to the coefficient congruence
\eqref{eq:hlj} to express $\eps(m)P(\ell^jm)$ modulo~$\ell^a$
in terms of the first Fourier coefficient of
$h_{\ell,j}\act\mathcal W_m$.

\begin{lemma}\label{lem:inversion}
Let $j\geq1$ or, if $\chi(\ell)=-1$, $j=0$.
Put $h=h_{\ell,j}$ as in Proposition~\ref{pr:construction}, and let $\mu$ denote
the M\"obius function. If $(m,6\ell)=1$, then
\begin{equation}\label{eq:invert}
 \eps(m)P(\ell^jm)\equiv
 \sum_{d\mid m}\mu(d)\chi(d)d^{\lambda-1}a_h(m/d)
 =a_{h\act\mathcal W_m}(1)\pmod{\ell^a}.
\end{equation}
\end{lemma}

\begin{proof}
Put $u(d)=\chi(d)d^{\lambda-1}$ and $b(m)=\eps(m)P(\ell^jm)$.
Since $u$ is completely multiplicative, \eqref{eq:hlj} gives
\begin{align*}
 \sum_{d\mid m}\mu(d)u(d)a_h(m/d)
 &\equiv\sum_{de\mid m}\mu(d)u(d)u(e)b(m/(de))\\
 &=\sum_{k\mid m}u(k)b(m/k)\sum_{d\mid k}\mu(d)
 =b(m)\pmod{\ell^a}.
\end{align*}
Expanding the product and using the multiplicativity of the
Hecke operators, we obtain
\[
 \mathcal W_m
 =\prod_{s^e\parallel m}\bigl(T_{s^e}-u(s)T_{s^{e-1}}\bigr)
 =\sum_{d\mid m}\mu(d)u(d)T_{m/d}.
\]
The result follows from $a_{h\act T_{m/d}}(1)=a_h(m/d)$.
\end{proof}

\section{Nonvanishing at split primes}\label{sec:split}

Let $K=\QQ(\sqrt{-23})$ with ring of integers $\OK$. The aim of this section is to prove the following proposition for primes which split in $K$.

\begin{proposition}\label{pr:split}
Let $\ell\geq5$ be a prime which splits in $K$. For every $j\geq1$,
there is a positive integer $m$ relatively prime to $6\ell$ such that
\[
                       P(\ell^jm)\not\equiv0\pmod\ell.
\]
\end{proposition}

Unless otherwise indicated, let $\ell\geq5$ be a prime
that splits in $K$. Recall from Section~\ref{sec:lifts} that
$\chi(n)=\leg{-23}{n}=\leg{n}{23}$ and $\eps(n)=\leg{12}{n}$.
Thus $\chi(\ell)=1$, and $\ell\geq13$ since $5$, $7$ and $11$
are inert in $K$. For a meromorphic modular form $f$ with
$\ell$-integral coefficients, $\ov f$ denotes its coefficientwise
reduction modulo~$\ell$.

\subsection{A Shimura lift of weight \texorpdfstring{$\ell-3$}{ell minus 3}}\label{ss:small}
Recall from Section~\ref{ss:lift} that, by~\cite[(2.6)]{AAT},
there is a cusp form $f_\ell$ with integral Fourier
coefficients such that
\begin{align*}
 f_\ell(z)&=\sum_{n\geq1}b_{f_\ell}(n)q^{n/24}
                   \in S_{(\ell-2)/2}(1,\nu_\eta^{-\ell}),\\
 b_{f_\ell}(n)&\equiv p\left(\frac{\ell n+1}{24}\right)\pmod\ell
                    \qquad(n\geq1).
\end{align*}
Since $\ell\ne23$, the integer $23\ell$ is squarefree.
Moreover, $23\ell\equiv-\ell\pmod{24}$. The Shimura lift $\Shlift_{23\ell}(f_\ell)$ in \eqref{eq:aad} is
a cusp form of weight $\ell-3$ on $\Gamma_0(6)$. Let
\[
 g=\ov{\Shlift_{23\ell}(f_\ell)}, \text{ and }
 g_j=\eps(\ell)^{j-1}(g\act U_\ell^{j-1})\quad (j\geq1).
\]
Here $U_\ell^0$ is the identity. Since $T_\ell\equiv U_\ell\pmod\ell$
in weight $\ell-3$, each $g_j$ is a cusp form of this weight on
$\Gamma_0(6)$ over $\FF_\ell$.

We claim that for every $j\geq1$ and $n\geq1$,
\begin{equation}\label{eq:gj}
 a_{g_j}(n)=\sum_{\substack{dm=n\\\ell\nmid d}}
 \chi(d)d^{-2}\eps(m)P(\ell^jm)\quad\text{in }\FF_\ell.
\end{equation}
By the Shimura lift formula \eqref{eq:aad} with
$t=23\ell$ and $\lambda=(\ell-3)/2$, we have
\[
 a_g(n)=\sum_{dm=n}\leg{d}{23\ell}d^{(\ell-5)/2}\eps(m)
          \ov{b_{f_\ell}(23\ell m^2)}\quad\text{in }\FF_\ell.
\]
To prove \eqref{eq:gj} for $j=1$, we note that
\[
 b_{f_\ell}(23\ell m^2)\equiv
 p\left(\frac{23\ell^2m^2+1}{24}\right)=P(\ell m)\pmod\ell.
\]
If $\ell\nmid d$, then we have
\[
 \leg{d}{23\ell}d^{(\ell-5)/2}
 =\chi(d)\leg{d}{\ell}d^{(\ell-5)/2}
 \equiv\chi(d)d^{\ell-3}\equiv\chi(d)d^{-2}\pmod\ell.
\]
Since $\leg{d}{23 \ell}=0$ if $\ell\mid d$, we have  \eqref{eq:gj} for $j=1$.

Suppose now that \eqref{eq:gj} holds for $j$. From the definition of $g_j$, we have
\begin{align*}
 a_{g_{j+1}}(n)
 &=\eps(\ell)a_{g_j}(\ell n)\\
 &=\eps(\ell)\sum_{\substack{dm=n\\\ell\nmid d}}
       \chi(d)d^{-2}\eps(\ell m)P(\ell^{j+1}m)\\
 &=\sum_{\substack{dm=n\\\ell\nmid d}}
       \chi(d)d^{-2}\eps(m)P(\ell^{j+1}m).
\end{align*}
This proves \eqref{eq:gj} by induction. Comparing \eqref{eq:hlj} with \eqref{eq:gj}, we obtain
\[
 h_{\ell,j}\equiv g_j\pmod\ell
 \qquad(j\geq1)
\]
as $q$-expansions. In particular, $h_{\ell,1}\equiv g\pmod\ell$.

Let $s=2$ or $3$. By the definition of $g_j$ and the Shimura lift
formula \eqref{eq:aad} with $t=23\ell$, we have
\[
g_j\mid U_s
=\varepsilon(\ell)^{j-1}
\sum_{n\geq 1}\sum_{dm=s\ell^{j-1}n}
\left(\frac{d}{23\ell}\right)d^{(\ell-5)/2}
\varepsilon(m)\overline{b_{f_\ell}(23\ell m^2)}q^n.
\]
Since $\varepsilon(m)=0$ whenever $s\mid m$, we have $s\mid d$
in every nonzero term. Replacing $d$ by $sd$, we obtain
\[
\begin{aligned}
g_j\mid U_s
&=\varepsilon(\ell)^{j-1}
\sum_{n\geq 1}\sum_{dm=\ell^{j-1}n}
\left(\frac{sd}{23\ell}\right)(sd)^{(\ell-5)/2}
\varepsilon(m)\overline{b_{f_\ell}(23\ell m^2)}q^n\\
&=\left(\frac{s}{23\ell}\right)s^{(\ell-5)/2}g_j.
\end{aligned}
\]
Since $\chi(s)=1$, Euler's criterion gives
\[
\left(\frac{s}{23\ell}\right)s^{(\ell-5)/2}
=\left(\frac{s}{\ell}\right)s^{(\ell-5)/2}
\equiv s^{\ell-3}\equiv s^{-2}\pmod{\ell}.
\]
Thus
\begin{equation}\label{eq:U2-U3}
g_j\mid U_2=2^{-2}g_j,\qquad
g_j\mid U_3=3^{-2}g_j.
\end{equation}

\subsection{A meromorphic modular form of weight four}\label{ss:mero}
For a binary quadratic form $Q=[a,b,c]$, let
$Q(X,Y)=aX^2+bXY+cY^2$. Let
\begin{equation}\label{eq:Fdef}
 F(z)=\frac1{4\pi^2}
 \sum_{\substack{[a,b,c]\in\ZZ^3,\ a>0,\ 6\mid a\\ b^2-4ac=-23}}
              \frac{\eps(b)}{Q(z,1)^2}.
\end{equation}
Since $b^2\equiv1\pmod{24}$, the signs $\eps(b)$ corresponding to
$b\equiv1,5,7,11\pmod{12}$ are $1,-1,-1,1$, respectively.
Thus $F$ is the form $F_{-23}$ of L\"obrich and Schwagenscheidt
\cite[(1.4)]{LS}. It is a meromorphic modular form of weight $4$
on $\Gamma_0(6)$ that vanishes at every cusp.
By~\cite[Proposition~1.7]{LS}, its Fourier coefficients satisfy
\begin{equation}\label{eq:F}
           a_F(n)=n\sum_{dm=n}\chi(d)m^2\eps(m)P(m).
\end{equation}
Thus $a_F(n)\in\ZZ$ for all $n\geq1$ and $a_F(1)=1$.

For a positive integer $N$, let $X_0(N)$ and $X_1(N)$ denote
the compactified modular curves associated with $\Gamma_0(N)$
and $\Gamma_1(N)$, respectively.
To study the values of $\ov F$ at supersingular points,
we first determine the poles of $F$ and bound the sum
of their orders.

\begin{lemma}\label{lem:poles}
The poles of $F$ on $X_0(6)$ are CM points of discriminant $-23$.
The sum of the orders of the poles of $F$ on $X_0(6)$
is at most~$24$.
\end{lemma}

\begin{proof}
The series in \eqref{eq:Fdef} converges normally away from the zeros
of the polynomials $Q(z,1)$ by the estimate in
\cite[Proposition~2.1]{Beng}.

For each quadratic form $Q=[a,b,c]$ in \eqref{eq:Fdef}, let
\[
 z_Q=\frac{-b+i\sqrt{23}}{2a}
\]
be the unique zero of $Q(z,1)$ in the upper half-plane.
The point $z_Q$ determines $a$ and $b$, and hence $c$.
Thus only the summand indexed by $Q$ in \eqref{eq:Fdef}
has a pole at $z_Q$. Since
\[
\begin{aligned}
 Q(z,1)
 &=(z-z_Q)\bigl(2az_Q+b+a(z-z_Q)\bigr)\\
 &=(z-z_Q)\bigl(i\sqrt{23}+a(z-z_Q)\bigr),
\end{aligned}
\]
we obtain
\[
 \lim_{z\to z_Q}(z-z_Q)^2F(z)
 =-\frac{\eps(b)}{92\pi^2}\ne0.
\]
Hence $F$ has a pole of order two at $z_Q$.
Since $\Gamma_0(6)$ has no elliptic points, the corresponding
pole on $X_0(6)$ also has order two.

Under the moduli interpretation of $X_0(6)$, the point represented
by $z_Q$ corresponds to the isomorphism class of the pair $(E,C)$,
where
\[
 \Lambda=\ZZ z_Q+\ZZ,\qquad E=\CC/\Lambda,\qquad
 C=\langle 1/6+\Lambda\rangle\subset E[6].
\]
Multiplication by $az_Q$ preserves $\Lambda$, since
\[
 (az_Q)z_Q=-bz_Q-c,\qquad (az_Q)1=az_Q.
\]
The order $\ZZ[az_Q]$ has discriminant $-23$, which is fundamental.
It follows that $\ZZ[az_Q]=\End(E)=\OK$.

A reduced positive definite binary quadratic form $[a',b',c']$
of discriminant $-23$ satisfies $a'\leq\sqrt{23/3}<3$.
The only such forms are $[1,1,6]$ and $[2,\pm1,3]$.
Hence there are three isomorphism classes of elliptic curves
with endomorphism ring $\OK$.

We next consider the subgroup $C$. Since $6\mid a$ in
\eqref{eq:Fdef}, we have $az_Q/6\in\Lambda$.
Thus $C$ is stable under $\OK$. For $s=2,3$ we have
\[
 E[s]\simeq\Lambda/s\Lambda\simeq\OK/s\OK\simeq\FF_s\times\FF_s
\]
as $\OK$-modules, since $\Lambda$ is an invertible fractional
$\OK$-ideal and $s$ splits in $K$. For each $s\in\{2,3\}$, there are exactly two subgroups
$D\subseteq E[s]$ of order $s$ satisfying
$\alpha(D)\subseteq D$ for every $\alpha\in\OK$.
Under the above isomorphism, these subgroups correspond to
$\FF_s\times\{0\}$ and $\{0\}\times\FF_s$. Thus for each $E$ there
are at most four possibilities for $C=C[2]\oplus C[3]$. This gives
at most $3\cdot2\cdot2=12$ poles on $X_0(6)$, each of order two.
\end{proof}

Since $F$ has weight four, we have
\[
 (F\act T_\ell)(z)=\ell^3 F(\ell z)
       +\frac1\ell\sum_{j=0}^{\ell-1}F\left(\frac{z+j}{\ell}\right).
\]
By \eqref{eq:F}, we have
\[
 a_{F\act U_\ell}(n)=a_F(\ell n)
 =\ell n\sum_{dm=\ell n}\chi(d)m^2\eps(m)P(m).
\]
We first consider the terms with $\ell\mid d$.
Replacing $d$ by $\ell d$ and using $\chi(\ell)=1$, we obtain
\[
\begin{aligned}
 \ell n\sum_{\substack{dm=\ell n\\ \ell\mid d}}
 \chi(d)m^2\eps(m)P(m)
 &=\ell n\sum_{dm=n}\chi(\ell d)m^2\eps(m)P(m)\\
 &=\ell a_F(n).
\end{aligned}
\]
For the remaining terms, we have $\ell\mid m$.
Replacing $m$ by $\ell m$, we obtain
\[
\begin{aligned}
 a_F(\ell n)-\ell a_F(n)
 &=\ell n\sum_{\substack{dm=n\\ \ell\nmid d}}
 \chi(d)(\ell m)^2\eps(\ell m)P(\ell m)\\
 &=\ell^3\eps(\ell)n
 \sum_{\substack{dm=n\\ \ell\nmid d}}
 \chi(d)m^2\eps(m)P(\ell m).
\end{aligned}
\]
Since $m^2\equiv n^2d^{-2}\pmod{\ell}$ whenever $dm=n$
and $\ell\nmid d$, comparison with \eqref{eq:gj} for $j=1$
gives
\begin{equation}\label{eq:Fdiff}
 \frac{a_F(\ell n)-\ell a_F(n)}{\ell^3}
 \equiv\eps(\ell)n^3a_g(n)\pmod{\ell}.
\end{equation}
Recalling that $F\act T_\ell=F\act U_\ell+\ell^3(F\act V_\ell)$,
we put
\[
 H=\ell^{-3}\bigl(F\act T_\ell-\ell F\bigr).
\]
Since $F$ vanishes at every cusp, so does $H$.

\begin{lemma}\label{lem:translate}
Let $\ell\geq 5$ be a prime that splits in
$K=\mathbb{Q}(\sqrt{-23})$.
Then $H$ has integral Fourier coefficients, and its reduction
modulo $\ell$ satisfies
\begin{equation}\label{eq:Hq}
       \ov H(q)=\ov F(q)^\ell+\eps(\ell)\Theta^3g(q)
\end{equation}
in $\FF_\ell[[q]]$. If $(E',C')$ represents a pole of $H$, then
$\End(E')$ is an order of conductor $1$ or $\ell$ in $K$.
\end{lemma}

\begin{proof}
For $n\geq 1$, the definition of $H$ gives
\[
\begin{aligned}
 a_H(n)
 &=\ell^{-3}\bigl(a_F(\ell n)+\ell^3a_F(n/\ell)-\ell a_F(n)\bigr)\\
 &=a_F(n/\ell)+\frac{a_F(\ell n)-\ell a_F(n)}{\ell^3}.
\end{aligned}
\]
The identity preceding \eqref{eq:Fdiff} shows that the quotient
on the right is an integer. By \eqref{eq:Fdiff}, its reduction
modulo $\ell$ is $\eps(\ell)n^3a_g(n)$.
Since $F$ has integral Fourier coefficients, so does $H$. As $a_F(n/\ell)=0$ when $\ell\nmid n$, we obtain
\[
\begin{aligned}
 \ov H(q)
 &=\sum_{n\geq 1}\overline{a_F(n)}q^{\ell n}
   +\eps(\ell)\sum_{n\geq 1}n^3a_g(n)q^n\\
 &=\ov F(q^\ell)+\eps(\ell)\Theta^3g(q)\\
 &=\ov F(q)^\ell+\eps(\ell)\Theta^3g(q).
\end{aligned}
\]

Let $x'\in X_0(6)$ be a pole of $H$ represented by $(E',C')$.
If $x'$ is also a pole of $F$, then $\End(E')=\OK$ by the proof
of Lemma~\ref{lem:poles}, so the conductor is $1$.

Suppose now that $F$ is regular at $x'$. Since
$F\act T_\ell=\ell^3H+\ell F$, the form $F\act T_\ell$ has a pole
at $x'$. Choose a representative $z$ of $x'$ in the upper half-plane.
If $F$ were regular at each of the points
\[
 \ell z,\qquad \frac{z+j}{\ell}\quad (j=0,\ldots,\ell-1),
\]
then the formula for $T_\ell$ in weight four would imply that
$F\act T_\ell$ is regular at $z$. Thus $F$ has a pole at some
point $\tau$ in this list.

For $w$ in the upper half-plane, put $\Lambda_w=\ZZ w+\ZZ$.
We may take $E'=\CC/\Lambda_z$. Let $E=\CC/\Lambda_\tau$.
Since $F$ has a pole at $\tau$, the proof of Lemma~\ref{lem:poles}
gives $\End(E)=\OK$.

If $\tau=\ell z$, then
\[
 \ell\Lambda_z=\ZZ\tau+\ell\ZZ\subseteq\Lambda_\tau,\qquad
 [\Lambda_\tau:\ell\Lambda_z]=\ell.
\]
If $\tau=(z+j)/\ell$, then $z=\ell\tau-j$ gives
\[
 \Lambda_z=\ZZ\ell\tau+\ZZ\subseteq\Lambda_\tau,\qquad
 [\Lambda_\tau:\Lambda_z]=\ell.
\]
Put $\Lambda'=u\Lambda_z$, where $u=\ell$ in the first case
and $u=1$ in the second. Then $E'\simeq\CC/\Lambda'$ and
$[\Lambda_\tau:\Lambda']=\ell$. Since the quotient group
$\Lambda_\tau/\Lambda'$ has order $\ell$, we have
\[
 \ell\Lambda_\tau\subseteq\Lambda'\subseteq\Lambda_\tau.
\]
For every $\alpha\in\OK=\End(E)$, we have
$\alpha\Lambda_\tau\subseteq\Lambda_\tau$. Hence
\[
 \ell\alpha\Lambda'
 \subseteq\ell\alpha\Lambda_\tau
 \subseteq\ell\Lambda_\tau
 \subseteq\Lambda'.
\]
Since
\[
 \End(E')=\{\beta\in\CC:\beta\Lambda'\subseteq\Lambda'\},
\]
we obtain
\[
 \ZZ+\ell\OK\subseteq\End(E').
\]

On the other hand, since $\tau\in K$, we have $z\in K$.
For every $\beta\in\End(E')$, we have
$\beta\Lambda_z\subseteq\Lambda_z$ and hence
$\beta=\beta\cdot1\in\Lambda_z\subseteq K$.
Moreover, $\beta$ is integral over $\ZZ$ since it satisfies
the monic characteristic polynomial of its action on
$\Lambda_z$. Thus
\[
 \ZZ+\ell\OK\subseteq\End(E')\subseteq\OK.
\]
Since $[\OK:\ZZ+\ell\OK]=\ell$ is prime, we conclude that
$\End(E')$ is either $\OK$ or $\ZZ+\ell\OK$, and its conductor
is therefore $1$ or $\ell$, respectively.
\end{proof}

\subsection{Reduction at supersingular points}\label{ss:ss}
On the noncuspidal locus, the map $X_1(6)\to X_0(6)$ sends
$(E,P_6)$ to $(E,\langle P_6\rangle)$, where $P_6$ is a point
of order six on $E$.
Since $(\ZZ/6\ZZ)^\times=\{\pm1\}$, this map is an isomorphism,
and the spaces of modular forms of even weight on $\Gamma_1(6)$
and $\Gamma_0(6)$ are the same. We work with $X_1(6)$ since the corresponding moduli problem
is representable over $\ZZ[1/6]$
(see~\cite[Section~9.3]{DI}).

Let $\mathcal O$ be the ring of integers of a finite extension of
$\QQ_\ell$ containing a primitive sixth root of unity $\zeta_6$.
At the cusp $\infty$ we use the point of order six on the Tate curve
represented by $\zeta_6$. We enlarge the extension as necessary.
Let $\mathcal X$ be the smooth proper model
of $X_1(6)$ over $\mathcal O$, and $X$ be its geometric special
fiber over $k=\ov{\FF}_\ell$. Let $\omega$ denote the Hodge bundle
on $\mathcal X$ and also its restriction to $X$. Its fiber at a
noncuspidal point represented by $(E,P_6)$ is the space of invariant
differentials on $E$. Let $\omega^j$ denote $\omega^{\otimes j}$.
For the facts about modular curves used here, see~\cite{Katz,KM}.

The index of $\Gamma_0(6)$ in $\SL_2(\ZZ)$ is $6(1+1/2)(1+1/3)=12$.
Since $X_0(6)$ has four cusps and no elliptic points, its genus is
$1+12/12-4/2=0$. The curve $X$ is connected of genus zero, and the
four cusps remain distinct on $X$. Let $Z$ be their sum. By the
Kodaira--Spencer isomorphism,
\[
 \omega^2\simeq\Omega^1_X(Z),\qquad
 2\deg\omega=2\operatorname{genus}(X)-2+\deg Z=2.
\]
We identify modular forms of weight $k'$ on $X$ with sections of
$\omega^{k'}$ and cusp forms with sections of $\omega^{k'}(-Z)$.
For a nonzero meromorphic section $G$, let $\operatorname{div}_0(G)$
and $\operatorname{div}_\infty(G)$ denote its divisors of zeros and
poles, respectively. The Hasse invariant $A$ has
weight $\ell-1$ and $q$-expansion $1$. Its zeros are simple and are
precisely the supersingular points of $X$~\cite[Section~IV]{Katz2}.
Thus, if $\mathcal S$ denotes the set of supersingular points, then
\begin{equation}\label{eq:hasse}
      \deg\omega=1,\qquad
      \operatorname{div}(A)=\sum_{x\in\mathcal S}x,\qquad
      \#\mathcal S=\ell-1 .
\end{equation}

We use the moduli interpretation of $X_1(6)$ and Deuring's reduction
theorem to show that the poles described in Lemmas~\ref{lem:poles}
and~\ref{lem:translate} specialize to ordinary points of $X$.

\begin{lemma}\label{lem:reduction}
Let $\ell\geq 5$ be a prime that splits in
$K=\mathbb{Q}(\sqrt{-23})$.
Then the reductions $\ov F$ and $\ov H$ are meromorphic sections
of $\omega^4$ on $X$. Both are regular at every supersingular
point and vanish at all four cusps. Moreover,
\[
             \deg\operatorname{div}_\infty(\ov F)\leq 24.
\]
\end{lemma}

\begin{proof}
We first show that $F$ and $H$ are defined over a number field.
By Lemmas~\ref{lem:poles} and~\ref{lem:translate}, the elliptic
curve corresponding to each pole of $F$ or $H$ has endomorphism
ring of discriminant $-23$ or $-23\ell^2$.
For each of these discriminants $D$, let $\mathcal H_D\in\ZZ[X]$
be the monic ring class polynomial whose roots are the $j$-invariants
of elliptic curves with endomorphism ring of discriminant $D$.
Let $h_D$ be the degree of $\mathcal H_D$ and
$j(z)=E_4(z)^3/\Delta(z)$ be the modular invariant. Put
\[
 C(z)=\prod_{D\in\{-23,-23\ell^2\}}
       \bigl(\Delta(z)^{h_D}\mathcal H_D(j(z))\bigr)^2.
\]
Each factor is holomorphic and has integral Fourier coefficients
and constant term~$1$.
The poles of $H$ have order at most two, since both projections of
the Hecke correspondence are unramified away from the cusps in
characteristic zero. Thus $CF$ and $CH$ are cusp forms with integral
Fourier coefficients. By the $q$-expansion principle
\cite[Theorem~12.3.4(2)--(3) and Remark~12.3.6]{DI}, $C$, $CF$ and
$CH$ are defined over $\QQ(\zeta_6)$, and hence so are $F$ and $H$.

By a theorem of Serre and Tate~\cite[Theorem~6(a)]{SerreTate},
every CM elliptic curve over a number field has potentially
good reduction at every finite place.
By Lemmas~\ref{lem:poles} and~\ref{lem:translate}, the elliptic
curves corresponding to the poles of $F$ or $H$ have complex
multiplication by orders in $K$ and hence have potentially
good reduction at every place above~$\ell$.
After a finite extension, we assume that these curves have
good reduction and that all poles and cusps are rational over
the fraction field of $\mathcal O$. We recall Deuring's reduction theorem
(see~\cite[pp.~1240--1241]{HMR}).
Let $E$ be an elliptic curve over a finite extension $L$ of
$\QQ_p$ with good reduction, and suppose that
$\End_{\overline L}(E)$ is an order of discriminant $D$
in an imaginary quadratic field. Then $E$ has ordinary
reduction if $p$ splits in $\QQ(\sqrt D)$ and supersingular
reduction if $p$ is inert or ramified in $\QQ(\sqrt D)$.

Let $E$ be an elliptic curve corresponding to a pole of $F$
or $H$. By Lemmas~\ref{lem:poles} and~\ref{lem:translate},
the geometric endomorphism ring of $E$ is an order of
conductor $f=1$ or $\ell$ in $K$.
The discriminant $D$ of this order is
\[
 D=f^2\operatorname{disc}(\OK)
 =\begin{cases}
   -23 & \text{if } f=1,\\
   -23\ell^2 & \text{if } f=\ell.
  \end{cases}
\]
In either case, we have
\[
 \QQ(\sqrt D)=\QQ(\sqrt{-23})=K.
\]
Since $\ell$ splits in $K$ by hypothesis, Deuring's reduction
theorem implies that $E$ has ordinary reduction at $\ell$. Since $\ell\nmid6$, the $\Gamma_1(6)$-structure on $E$
extends over $\mathcal O$.
Thus every pole of $F$ or $H$ specializes to an ordinary
point of $X$.

Let $G$ be either $F$ or $H$, and let $D_G$ be the closure
of $\operatorname{div}_\infty(G)$ in $\mathcal X$.
As a section of $\omega^4(D_G)$, $G$ is regular on the generic
fiber. Let $\pi$ be a uniformizer of $\mathcal O$ and let
$b\geq0$ be the least integer such that
\[
 \pi^bG\in H^0(\mathcal X,\omega^4(D_G)).
\]
If $b>0$, the restriction of $\pi^bG$ to $X$ is nonzero
by the minimality of $b$. However, its $q$-expansion at
infinity vanishes since $G$ has integral Fourier coefficients
and $D_G$ is disjoint from the cusps.
This contradicts the $q$-expansion principle on $X$.
Hence $b=0$, and therefore
\[
 \ov G\in H^0\bigl(X,\omega^4(D_G|_X)\bigr).
\]
Since $D_G|_X$ is supported on ordinary points, $\ov G$
is regular at every supersingular point of $X$.

The closure of each pole of $F$ in $\mathcal X$ is the image
of a section over $\mathcal O$ and hence meets the special
fiber with multiplicity one. Thus
\[
 \deg\operatorname{div}_\infty(\ov F)
 \leq\deg(D_F|_X)
 =\deg\operatorname{div}_\infty(F)
 \leq24,
\]
where the last inequality follows from
Lemma~\ref{lem:poles}.

As shown in Section~\ref{ss:mero}, $G$ vanishes at every
cusp in characteristic zero. Since $D_G$ is disjoint from
the cusp sections, $\ov G$ vanishes at all four cusps.
\end{proof}

\subsection{Nonvanishing of the Shimura lift modulo
\texorpdfstring{$\ell$}{ell}}\label{ss:initial}
The theta operator~\cite[Section~II, p.~55]{Katz2}
induces a map
\[
 \Theta\colon H^0(X,\omega^{k'})
 \longrightarrow H^0(X,\omega^{k'+\ell+1}).
\]
It preserves cusp forms and acts on $q$-expansions by
\[
 (\Theta f)(q)=q\,\frac{d}{dq}f(q).
\]

For $\ell\ne13$, we prove that $g\ne0$ by showing that
$(\Theta^3g)(x)\ne0$ for some supersingular point $x$ of $X$.
For $\ell=13$, we compute the first Fourier coefficient of $g$.

\begin{lemma}\label{lem:seed}
Let $\ell\geq 5$ be a prime that splits in
$K=\mathbb{Q}(\sqrt{-23})$.
Then the reduction $g=\ov{\Shlift_{23\ell}(f_\ell)}$ defined in
Section~\ref{ss:small} is nonzero.
\end{lemma}

\begin{proof}
The forms $A^4\ov H$ and $\Theta^3g$ have weights $4+4(\ell-1)=4\ell$
and $\ell-3+3(\ell+1)=4\ell$, respectively. We claim that
\begin{equation}\label{eq:ssidentity}
              A^4\ov H=\ov F^{\,\ell}+\eps(\ell)\Theta^3g
\end{equation}
as meromorphic sections of $\omega^{4\ell}$ on $X$.
Since $A$ has $q$-expansion $1$, the two sides of \eqref{eq:ssidentity}
have the same $q$-expansion by \eqref{eq:Hq}. Their difference is
a meromorphic section of $\omega^{4\ell}$ vanishing to infinite
order at the cusp $\infty$, and hence is zero.

Suppose first that $\ell\ne13$. We claim that $\ov F(x)\ne0$ for
some $x\in\mathcal S$. Since $a_{\ov F}(1)=1$, the section $\ov F$
is nonzero. If it vanished at every supersingular point, then its
zeros would include the $\ell-1$ points of $\mathcal S$ and the
four cusps. By Lemma~\ref{lem:reduction} and \eqref{eq:hasse},
\[
 (\ell-1)+4\leq\deg\operatorname{div}_0(\ov F)
  =4\deg\omega+\deg\operatorname{div}_\infty(\ov F)
  \leq4+24 .
\]
This gives $\ell\leq25$. Since $\ell\geq13$ and $\ell\ne13$,
we must have $\ell\in\{17,19,23\}$. However,
\[
 \chi(17)=\chi(19)=-1,\qquad \chi(23)=0,
\]
which contradicts $\chi(\ell)=1$.

Choose $x\in\mathcal S$ with $\ov F(x)\ne0$. Since $A(x)=0$ and
$\ov H$ is regular at $x$ by Lemma~\ref{lem:reduction}, evaluating
\eqref{eq:ssidentity} at $x$ gives
\[
 \eps(\ell)(\Theta^3g)(x)=-\ov F(x)^\ell\ne0.
\]
It follows that $\Theta^3g\ne0$, and hence $g\ne0$.

For $\ell=13$, equation~\eqref{eq:gj} gives
$a_g(1)=P(13)=p(162)$ in $\FF_{13}$. We compute this coefficient
using Euler's recurrence for $n\geq1$,
\[
 p(n)=\sum_{i\geq1}(-1)^{i-1}
 \left(p\left(n-\frac{i(3i-1)}2\right)
       +p\left(n-\frac{i(3i+1)}2\right)\right).
\]
Starting with $p(0)=1$ and taking $i=1,\ldots,10$ for $n=162$,
we obtain
\begin{align*}
 p(162)&\equiv (10+1)-(4+4)+(7+2)-(9+0)+(3+10)\\
       &\hspace{1.2em}-(5+11)+(8+12)-(1+0)+(6+11)-(11+2)\\
       &\equiv 10\pmod{13}.
\end{align*}
Thus $a_g(1)\ne0$ also in this case.
\end{proof}

\subsection{Injectivity of
\texorpdfstring{$U_\ell$ on $\Vell$}{U at ell on V ell}}
\label{ss:U}
For even $w$, let $S_w(6)$ denote the space of cusp forms of
weight $w$ on $\Gamma_0(6)$ over $\FF_\ell$ with trivial character.
Thus $S_w(6)$ consists of the sections of $\omega^w(-Z)$ on $X$
whose $q$-expansions at infinity lie in $\FF_\ell[[q]]$. By
\eqref{eq:U2-U3}, each $g_j$ belongs to the simultaneous eigenspace
\[
 \Vell=\{f\in S_{\ell-3}(6): f\act U_s=s^{-2}f\ \text{for }s=2,3\}.
\]
To prove that $U_\ell$ is injective on $\Vell$, we first establish
a relation among the first four Fourier coefficients of a cusp form
of weight six.

\begin{lemma}\label{split:six}
Let $\ell\geq5$ be a prime and put $k=\overline{\FF}_\ell$.
Let $f$ be a cusp form of weight $6$ on $\Gamma_0(6)$ over $k$
with Fourier expansion
\[
                   f(q)=\sum_{n\geq1}a_f(n)q^n.
\]
If
\[
              a_f(n)=n^2a_f(1)\qquad (n=2,3,4),
\]
then $f=0$.
\end{lemma}

\begin{proof}
Since $X$ has genus zero and $\deg\omega^6(-Z)=6-4=2$, the space
$H^0(X,\omega^6(-Z))$ of cusp forms of weight six has dimension
three.

Put
\[
 B(z)=\prod_{d\mid6}\eta(dz)^2
     =q-2q^2-3q^3+4q^4+O(q^5).
\]
Since
\[
 \sum_{d\mid6}2d=\sum_{d\mid6}2(6/d)=24
\]
and $\prod_{d\mid6}d^2$ is a square, the criterion for
eta-quotients shows that $B$ is a modular form of weight four
on $\Gamma_0(6)$ with trivial character.
Moreover, $B$ vanishes at every cusp since all the exponents
in the eta-product are positive.

For $d=2,3,6$, the form $dE_2(dz)-E_2(z)$ is holomorphic of
weight two on $\Gamma_0(d)$. Hence
\[
 J_d(z)=B(z)\bigl(dE_2(dz)-E_2(z)\bigr)
\]
is a cusp form of weight six on $\Gamma_0(6)$. From
$E_2(z)=1-24\sum_{n\geq1}\sigma_1(n)q^n$ we obtain
\[
 a_{J_d}(n)=(d-1)a_B(n)+
   24\sum_{i=1}^{n-1}\sigma_1(i)\bigl(a_B(n-i)-d\,a_B(n-di)\bigr).
\]
Thus the first four Fourier coefficients of $J_2$, $J_3$ and $J_6$
are the rows of the matrix, respectively.
\[
 \begin{pmatrix}
     1&22&-27&-20\\
     2&20&18&-184\\
     5&14&9&-100
 \end{pmatrix}.
\]
The determinant of the submatrix formed by the first three columns
is $3456=2^7 3^3$, which is nonzero in $k$. Thus the reductions of
$J_2,J_3,J_6$ form a basis of $H^0(X,\omega^6(-Z))$.
Let $C_i$ be the $i$th column of the above $3\times4$ matrix. Then
$C_4=4C_1-6C_2-4C_3$. Hence the Fourier coefficients of $f$ satisfy
\[
                 a_f(4)=4a_f(1)-6a_f(2)-4a_f(3) .
\]
Under the hypotheses of the lemma, this gives
$16a_f(1)=(4-24-36)a_f(1)$, so $72a_f(1)=0$. Since $\ell\geq5$, we have
$a_f(1)=a_f(2)=a_f(3)=0$. The first three Fourier coefficients determine $f$
uniquely, and hence $f=0$.
\end{proof}

For a nonzero modular form $f$ of weight $k'$ on $X$, let $w(f)$
denote the \emph{filtration} of $f$, i.e., the least nonnegative integer
$j$ for which there exists a section of $\omega^j$ having the same
$q$-expansion at infinity as $f$.

By~\cite[Section~I, pp.~54--55]{Katz2}
(see also~\cite[(2.2)]{Choi}), we have
\[
                  w(f)\equiv k'\pmod{\ell-1}.
\]
Let $h\in H^0(X,\omega^{w(f)})$ have the same $q$-expansion
at infinity as $f$. Since $A$ has weight $\ell-1$ and
$q$-expansion $1$, the $q$-expansion principle implies that
\[
                  f=A^{(k'-w(f))/(\ell-1)}h.
\]
Thus $w(f)=k'$ if and only if $f$ is not divisible by $A$.
Note that division by $A$ preserves cuspidality since $A$
does not vanish at the cusps.

In the following lemma, we prove that $U_\ell$ is injective
on $\Vell$.

\begin{lemma}\label{lem:inject}
Let $\ell\geq13$ be a prime. Then the operator $U_\ell$
induces an injective $\FF_\ell$-linear map
\[
                  U_\ell\colon\Vell\longrightarrow\Vell.
\]
\end{lemma}

\begin{proof}
Since $\ell\nmid 6$ and $\ell-3>1$, cusp forms of weight $\ell-3$
on $\Gamma_1(6)$ lift to characteristic zero
by~\cite[Theorem~12.3.2]{DI}. In even weight, the spaces of cusp
forms on $\Gamma_1(6)$ and $\Gamma_0(6)$ are the same.
Reducing the formula \eqref{eq:hecke} for the action of $T_\ell$
on $q$-expansions modulo~$\ell$, we obtain
$T_\ell=U_\ell$ on $S_{\ell-3}(6)$.
Since $U_\ell$ commutes with $U_2$ and $U_3$, it preserves $\Vell$.

Suppose that $0\ne f\in\Vell$ satisfies $f\act U_\ell=0$.
By~\cite[(2.2)]{Choi}, we have $w(f)\equiv\ell-3\pmod{\ell-1}$.
Since $0\leq w(f)\leq\ell-3<\ell-1$, it follows that $w(f)=\ell-3$.
In particular, $3\leq w(f)\leq\ell$. Applying the filtration formula
of~\cite[Proposition~2.1]{Choi} with $w(f)=\ell-3$, we obtain
\[
 w(\Theta^4 f)
 =w\bigl(\Theta^{\ell-w(f)+1}f\bigr)
 =\ell+3-w(f)=6.
\]

Since $\Theta^4 f$ is a cusp form of weight
$5\ell+1=6+5(\ell-1)$ and filtration $6$, we have
\[
 \Theta^4 f=A^5G \qquad\text{for some }0\ne G\in S_6(6).
\]
As $A$ has $q$-expansion $1$, we have $a_G(n)=n^4a_f(n)$ for
every $n\geq1$. For $s=2,3$, the relation $f\act U_s=s^{-2}f$
gives
\[
 a_G(sn)=(sn)^4a_f(sn)=s^2n^4a_f(n)=s^2a_G(n).
\]
Thus $G\act U_s=s^2G$ for $s=2,3$. In particular,
\[
 a_G(2)=4a_G(1),\qquad a_G(3)=9a_G(1),\qquad
 a_G(4)=4a_G(2)=16a_G(1).
\]
Lemma~\ref{split:six} now implies that $G=0$, a contradiction.
\end{proof}

We are ready to prove Proposition~\ref{pr:split}.

\begin{proof}[Proof of Proposition~\ref{pr:split}]
By the eigenvalue relations for $U_2$ and $U_3$ in
\eqref{eq:U2-U3}, we have $g=g_1\in\Vell$.
Moreover, $g\ne0$ by Lemma~\ref{lem:seed}.
Since $U_\ell$ is an injective endomorphism of $\Vell$
by Lemma~\ref{lem:inject} and $\eps(\ell)=\pm1$, we obtain
\[
 g_j=\eps(\ell)^{j-1}(g\act U_\ell^{j-1})\ne0
 \qquad(j\geq1).
\]

Fix $j\geq1$ and let $n$ be the least positive integer
for which $a_{g_j}(n)\ne0$.
Since $g_j$ is a nonzero section of $\omega^{\ell-3}$
and $\deg\omega=1$, we have
\[
 n=\ord_\infty(g_j)
 \leq\deg\omega^{\ell-3}=\ell-3<\ell.
\]
In particular, $\ell\nmid d$ and $\ell\nmid m$ for every
factorization $n=dm$.
By the formula \eqref{eq:gj} for the Fourier coefficients
of $g_j$, we have
\[
 0\ne a_{g_j}(n)
 =\sum_{dm=n}\chi(d)d^{-2}\eps(m)P(\ell^jm)
 \quad\text{in }\FF_\ell.
\]
Hence there is a factorization $n=dm$ for which
$\eps(m)\ne0$ and $P(\ell^jm)\not\equiv0\pmod\ell$.
Since $\eps(m)\ne0$ implies that $(m,6)=1$, we conclude that
\[
 (m,6\ell)=1
 \qquad\text{and}\qquad
 P(\ell^jm)\not\equiv0\pmod\ell,
\]
as required.

\end{proof}

\section{Simultaneous nonvanishing}\label{sec:unit}

Let $M>1$ be an integer relatively prime to $6$.
For each prime $\ell\mid M$, let $a_\ell=v_\ell(M)$. Let
\[
 \alpha=v_{23}(M), M'=M/23^\alpha \text{ and }
 R=\prod_{\substack{\ell\mid M\\\chi(\ell)\ne-1}}\ell .
\]
If $\chi(\ell)=-1$ for every prime divisor $\ell$ of $M$,
we set $R=1$. We prove that there exist a positive even integer $B$ and a prime
$q_0\nmid6M$ such that
$(P(R^Bq_0),M)=1$.

For each prime $\ell\mid M$, let $\lambda_\ell$ and $h_\ell$
be as in Proposition~\ref{pr:construction} with $a=a_\ell$, and put
$w_\ell=2\lambda_\ell$. Then
\begin{equation}\label{eq:weights}
 \varphi(\ell^{a_\ell})\mid(\lambda_\ell+1),\qquad
 h_{\ell,j}=\eps(\ell)^j(h_\ell\act T_\ell^j)
       \in S_{w_\ell}^{\newspace}(\Gamma_0(6)).
\end{equation}
For each positive even integer $B$, let
\begin{equation}\label{eq:j}
 j_\ell=\begin{cases} B&\text{if }\ell\mid R,\\
                       0&\text{if }\ell\nmid R,\end{cases}
 \text{ and } N_\ell=R^B/\ell^{j_\ell}.
\end{equation}
Recall that $\chi(\ell)=-1,0,1$ according as $\ell$ is inert,
ramified or split in $K$.
By \eqref{eq:j}, $j_\ell=0$ if and only if $\ell$ is inert in $K$.
Thus the coefficient congruence \eqref{eq:hlj} holds with $j=j_\ell$ for every $\ell\mid M$.

For each positive even integer $B$ and each prime $\ell\mid M$,
there is a positive integer $m_\ell=m_\ell(B)$ such that
\begin{equation}\label{eq:localunit}
      (m_\ell,6\ell)=1,\qquad
      P(\ell^{j_\ell}m_\ell)\not\equiv0\pmod\ell .
\end{equation}
If $\ell$ splits in $K$, then \eqref{eq:localunit} follows from
Proposition~\ref{pr:split}.
If $\ell$ is inert, we take $m_\ell=1$, since $j_\ell=0$ and $P(1)=1$.
For the ramified prime $\ell=23$, Ono's congruence
\cite[p.~296, (4)]{Ono} gives
\begin{equation}\label{eq:ono}
 P(23^j)\equiv5^j\pmod{23}\qquad(j\geq0).
\end{equation}
Since $j_{23}=B$, we may again take $m_{23}=1$.
Since $\eps(m_\ell)=\pm1$, the M\"obius inversion formula
\eqref{eq:invert} in Lemma~\ref{lem:inversion} and
\eqref{eq:localunit} imply that
\[
 a_{h_{\ell,j_\ell}}(n)\not\equiv0\pmod\ell
 \qquad\text{for some }n\mid m_\ell.
\]

We first choose $B$ so that
\[
 P(R^Bm)\equiv P(\ell^{j_\ell}m)\pmod{\ell^{a_\ell}}
\]
for every prime $\ell\mid M$ and every positive integer $m$
with $(m,6M)=1$.
We then use the Chebotarev density theorem to find a single
prime $q_0\nmid6M$ such that \eqref{eq:localunit} holds with
$m_\ell=q_0$ for every prime $\ell\mid M$.

\subsection{A lattice of cusp forms}\label{ss:coeff}
Fix a prime $\ell\mid M$.
Let $f_1,\ldots,f_d$ be a basis of
$S_{w_\ell}^{\newspace}(\Gamma_0(6))$ consisting of normalized newforms.
Their Fourier coefficients are algebraic integers
(see~\cite[Section~6.3 and Corollary~12.4.5]{DI}).
For each $i$ we have
\[
 a_{f_i}(1)=1,\qquad f_i\act T_s=a_{f_i}(s)f_i
                  \qquad(s\text{ prime},\ s\nmid6).
\]

Fix an embedding $\ov\QQ\hookrightarrow\ov{\QQ_\ell}$ and let
$L$ be a finite extension of $\QQ_\ell$ containing the images
of the coefficient fields of the $f_i$. We take $L$ large enough that
the $\ell$-adic Galois representations attached to the $f_i$ are
defined over $L$. Let $\mathcal O_L$ be the ring
of integers of $L$ and $\mathfrak p_L$ its maximal ideal. We normalize
$v_\ell$ by $v_\ell(\ell)=1$ and let $v_\ell(0)=+\infty$.
For $x,y\in L$, the congruence $x\equiv y\pmod{\ell^b}$ means that
$x-y\in\ell^b\mathcal O_L$.

Let $V$ be the $L$-span of $f_1,\ldots,f_d$ and let
\[
 \Lambda=\{h\in V:a_h(n)\in\mathcal O_L
                  \text{ for all }n\geq1\}.
\]
We need a uniform bound for the denominators of the $c_i$ in
$h=\sum_i c_if_i$ as $h$ varies over $\Lambda$. Since the
$q$-expansions of the $f_i$ are linearly independent, we may choose
positive integers $n_1,\ldots,n_d$ such that
$T=(a_{f_i}(n_j))_{1\leq j,i\leq d}$ is nonsingular. Let
\[
 \delta=\det T,\qquad d_\ell=\lceil v_\ell(\delta)\rceil.
\]
For $h=\sum_i c_i f_i\in\Lambda$, Cramer's rule gives
\begin{equation}\label{eq:den}
 \begin{pmatrix}c_1\\ \vdots\\c_d\end{pmatrix}
 =\delta^{-1}\operatorname{adj}(T)
     \begin{pmatrix}a_h(n_1)\\ \vdots\\ a_h(n_d)\end{pmatrix}, \text{ and so }
  v_\ell(c_i)\geq-d_\ell.
\end{equation}
It also follows from \eqref{eq:den} that every
$h\in S_{w_\ell}^{\newspace}(\Gamma_0(6))$ with Fourier coefficients
in $\ZZ$ belongs to $\Lambda$ under the chosen embedding.

If $x_i,y_i\in L$ satisfy
$x_i\equiv y_i\pmod{\ell^{a_\ell+d_\ell}}$ for all $i$, then
$c_i(x_i-y_i)\in\ell^{a_\ell}\mathcal O_L$ by \eqref{eq:den}. Hence
\begin{equation}\label{eq:transfer}
 \sum_i c_ix_if_i\equiv\sum_i c_iy_if_i\pmod{\ell^{a_\ell}}.
\end{equation}
In the basis $f_1,\ldots,f_d$ we have
$\mathcal O_L^d\subseteq\Lambda\subseteq\ell^{-d_\ell}\mathcal O_L^d$.
Thus $\Lambda$ is an $\mathcal O_L$-lattice in $V$, stable under
$T_s$ for every prime $s\nmid6$ by \eqref{eq:hecke}.
Two elements of $\Lambda$ have the same image in
$\Lambda/\ell^{a_\ell}\Lambda$ if and only if their Fourier
coefficients are congruent modulo $\ell^{a_\ell}$.

\subsection{The choice of the exponent \texorpdfstring{$B$}{B}}\label{ss:period}
For each prime $s\nmid6\ell$, the sequence $(T_{s^e})_{e\geq0}$
is periodic on $\Lambda/\ell^{a_\ell}\Lambda$.
We use this fact to choose $B$ independently of $\ell$.

\begin{lemma}\label{lem:remove}
With the above notation, assume that $M>1$ is an integer relatively prime to $6$.
Then, there exists a positive even integer $B_0$ such that if $B$ is a positive multiple of $B_0$ and $m$ is a positive
integer with $(m,6M)=1$, then
\begin{equation}\label{eq:remove}
 P(R^Bm)\equiv P(\ell^{j_\ell}m)\pmod{\ell^{a_\ell}}
\end{equation}
for every prime divisor $\ell$ of $M$.
Here $a_\ell=v_\ell(M)$ and $j_\ell=v_\ell(R^B)$.
\end{lemma}

\begin{proof}
Fix $\ell\mid M$ and let $s\mid R$ be a prime distinct from $\ell$.
We use the notation of Section~\ref{ss:invert} with
$\lambda=\lambda_\ell$. Since $s\ne\ell$, we have
$D_s=s^{w_\ell-1}\in\ZZ_\ell^\times$. The matrices
\[
 A_s=\begin{pmatrix}T_s&1\\-D_s&0\end{pmatrix},
 \qquad
 A_s^{-1}=\begin{pmatrix}0&-D_s^{-1}\\1&D_s^{-1}T_s\end{pmatrix}
\]
act on row vectors in $(\Lambda/\ell^{a_\ell}\Lambda)^{\oplus2}$
and are inverses of one another. For a row vector $(f,g)$, we have
\[
 (f,g)\act A_s=\bigl(f\act T_s-D_s g,\,f\bigr).
\]
By the Hecke recurrence \eqref{eq:goodrec} and the convention
$T_{s^{-1}}=0$, we have
\[
 (f,0)\act A_s^e=\bigl(f\act T_{s^e},\,f\act T_{s^{e-1}}\bigr)
                 \qquad(e\geq0).
\]
Since the module is finite, $A_s$ has finite order, say $d_{\ell,s}$.
If $B$ is a positive multiple of $d_{\ell,s}$, then $A_s^B=1$, so
$T_{s^B}=1$ and $T_{s^{B-1}}=0$ on $\Lambda/\ell^{a_\ell}\Lambda$.
By the definition of $W_{s,B}$, we obtain
\[
 f\act W_{s,B}=f\act T_{s^B}-c_s(f\act T_{s^{B-1}})
       \equiv f\pmod{\ell^{a_\ell}}\qquad(f\in\Lambda).
\]

Let $B_0$ be the least common multiple of $2$ and the integers
$d_{\ell,s}$ for all pairs of distinct primes $\ell\mid M$ and
$s\mid R$. Let $B$ be a positive multiple of $B_0$ and put
$h=h_{\ell,j_\ell}$. Since $B$ is even, $N_\ell$ is a square and
$\eps(N_\ell)=1$.
By \eqref{eq:j} and the assumption $(m,6M)=1$, we have $(N_\ell,m)=1$
and $(N_\ell m,6\ell)=1$.
Since $N_\ell$ is the product of the $s^B$ with $s\mid N_\ell$,
the operator $\mathcal W_{N_\ell}=\prod_{s\mid N_\ell}W_{s,B}$
acts as the identity on $\Lambda/\ell^{a_\ell}\Lambda$.
Since $h\act\mathcal W_m\in\Lambda$ and
$\mathcal W_{N_\ell m}=\mathcal W_m\mathcal W_{N_\ell}$,
Lemma~\ref{lem:inversion} gives
\begin{align*}
 \eps(m)P(R^Bm)
 &\equiv a_{h\act\mathcal W_{N_\ell m}}(1)\\
 &=a_{(h\act\mathcal W_m)\act\mathcal W_{N_\ell}}(1)\\
 &\equiv a_{h\act\mathcal W_m}(1)
 \equiv\eps(m)P(\ell^{j_\ell}m)\pmod{\ell^{a_\ell}} .
\end{align*}
Since $\eps(m)=\pm1$, this proves \eqref{eq:remove}.
\end{proof}

By Lemma~\ref{lem:remove}, the congruence \eqref{eq:remove}
holds for every positive multiple $B$ of $B_0$. Suppose that $23\mid M$. For use in Section~\ref{sec:finish},
we impose an additional condition on $B$. More precisely,
we show that for every sufficiently large positive multiple
$B$ of $B_0$, the form $h_{23,B}$ is congruent modulo~$23^\alpha$
to a linear combination of newforms that are ordinary at $23$.

Let $f_1,\ldots,f_d$ be the normalized newforms in
$S_{w_{23}}^{\newspace}(\Gamma_0(6))$. Then
\[
 h_{23}=\sum_{i=1}^d b_i f_i
 \qquad (b_i\in L).
\]
For each $i$, let $\beta_i=a_{f_i}(23)$.
The newform $f_i$ is ordinary at $23$ if $v_{23}(\beta_i)=0$.
Since $\eps(23)=1$ and $f_i\act T_{23}=\beta_i f_i$,
the definition of $h_{23,B}$ in \eqref{eq:weights} gives
\[
 h_{23,B}=h_{23}\act T_{23}^B
 =\sum_{i=1}^d b_i\beta_i^B f_i.
\]
Since the eigenvalues $\beta_1,\ldots,\beta_d$ are independent
of $B$, every sufficiently large positive multiple $B$ of $B_0$
satisfies
\begin{equation}\label{eq:slopes}
 Bv_{23}(\beta_i)\geq\alpha+d_{23}
 \qquad\text{for every }i\text{ with }v_{23}(\beta_i)>0.
\end{equation}
If $f_i$ is nonordinary at $23$, then
\eqref{eq:den} and \eqref{eq:slopes} give
\[
 v_{23}(b_i\beta_i^B)
 =v_{23}(b_i)+Bv_{23}(\beta_i)
 \geq-d_{23}+Bv_{23}(\beta_i)\geq\alpha.
\]
Hence
\begin{equation}\label{eq:ordinary}
 h_{23,B}\equiv h^{\ord}:=
 \sum_{v_{23}(\beta_i)=0}b_i\beta_i^B f_i\pmod{23^\alpha}.
\end{equation}

If $23\mid M$, let $B$ be a positive multiple of $B_0$
satisfying \eqref{eq:slopes}. Otherwise, let $B=B_0$.
For each prime $\ell\mid M$, let $m_\ell$ be as in
\eqref{eq:localunit} for this value of $B$ and let
$H_\ell=h_{\ell,j_\ell}$. Combining the congruence \eqref{eq:remove} in
Lemma~\ref{lem:remove} with the M\"obius inversion formula
\eqref{eq:invert} in Lemma~\ref{lem:inversion}, we obtain
\begin{equation}\label{eq:bridge}
 \eps(m)P(R^Bm)
 \equiv\eps(m)P(\ell^{j_\ell}m)
 \equiv a_{H_\ell\act\mathcal W_m}(1)
 \pmod{\ell^{a_\ell}}
\end{equation}
for every positive integer $m$ with $(m,6M)=1$.

\subsection{Fourier coefficients and traces of Frobenius}\label{ss:galois}
Let $G_\QQ=\Gal(\ov\QQ/\QQ)$. For each prime $\ell$, let
$\chi_\ell\colon G_\QQ\to\ZZ_\ell^\times$ denote the $\ell$-adic
cyclotomic character. For each prime $p$, fix a prime of $\ov\QQ$
above $p$ and let $\Frob_p\in G_\QQ$ be a lift of arithmetic
Frobenius at this prime. Thus $\chi_\ell(\Frob_p)=p$ for $p\ne\ell$.

Fix a prime $\ell\mid M$ and keep the notation of
Section~\ref{ss:coeff}. For each $i$, let
$\rho_i\colon G_\QQ\to\GL_2(L)$ be the $\ell$-adic Galois
representation attached to $f_i$. By~\cite[Theorem~2.1(1)]{AAT},
$\rho_i$ is continuous and unramified outside $6\ell$, and it satisfies
\begin{equation}\label{gal:frob}
 \tr\rho_i(\Frob_p)=a_{f_i}(p)\;\;(p\nmid6\ell) \quad \text{ and } \quad
 \det\rho_i=\chi_\ell^{w_\ell-1}.
\end{equation}
Since each $f_i$ is a newform on $\Gamma_0(6)$ with trivial
character and $6$ is squarefree, the restrictions of $\rho_i$
to the inertia subgroups at $2$ and $3$ are unipotent
by~\cite[Theorem~2.1(2)]{AAT}.

For each $i$, choose an $\mathcal O_L$-lattice in the space of
$\rho_i$. Its stabilizer is open in the compact group
$\rho_i(G_{\QQ})$, so its orbit is finite. The sum of the
lattices in this orbit is a $G_{\QQ}$-stable $\mathcal O_L$-lattice.
With respect to an $\mathcal O_L$-basis of this lattice,
we regard $\rho_i$ as a representation
$G_\QQ\to\GL_2(\mathcal O_L)$.
Recall that $a_\ell=v_\ell(M)$ and that, by \eqref{eq:den},
$v_\ell(c_i)\geq-d_\ell$ for every $h=\sum_i c_if_i\in\Lambda$.
Let $r_\ell=a_\ell+d_\ell$.
Let
\[
 \rho_{i,r_\ell}\colon G_\QQ\longrightarrow
 \GL_2(\mathcal O_L/\ell^{r_\ell}\mathcal O_L)
\]
be the representation obtained by reducing the entries of
$\rho_i(\sigma)$ modulo $\ell^{r_\ell}\mathcal O_L$
for every $\sigma\in G_\QQ$.
Let $\zeta_v$ be a primitive $v$th root of unity and $E_\ell$
be the compositum of $\QQ(\zeta_{\ell^{a_\ell}})$ and the fixed
fields of $\ker\rho_{i,r_\ell}$ for $1\leq i\leq d$. Then $E_\ell$
is a finite Galois extension of $\QQ$ unramified outside $6\ell$.

For $h=\sum_{i=1}^d c_i f_i\in\Lambda$ and $\sigma\in G_\QQ$, let
\[
 t(\sigma)=\bigl(\tr\rho_i(\sigma)\bigr)_{1\leq i\leq d},
 \text{ and }
 \mathcal T_h(\sigma)=\sum_{i=1}^d c_i\tr\rho_i(\sigma).
\]
By \eqref{gal:frob}, we have $\mathcal T_h(\Frob_p)=a_h(p)$ for $p\nmid6\ell$. From \eqref{eq:localunit} and Lemma~\ref{lem:inversion},
there is a divisor $n$ of $m_\ell$ such that
$a_{H_\ell}(n)\in\mathcal O_L^\times$.
The following lemma gives a sufficient condition on $\Frob_p$
for $a_{H_\ell}(p)$ to be a unit.

\begin{lemma}\label{lem:detect}
Suppose that $h=\sum_i c_i f_i\in\Lambda$ and
$a_h(n)\in\mathcal O_L^\times$ for some positive integer $n$ relatively prime to
$6\ell$. Then there is a conjugacy class $C$ in $\Gal(E_\ell/\QQ)$
such that $a_h(p)\in\mathcal O_L^\times$ for every prime $p\nmid6\ell$
with $\Frob_p|_{E_\ell}\in C$.
\end{lemma}

\begin{proof}
Let $\mathcal A$ be the $\ZZ_\ell$-span of $\{ t(\sigma) :  \sigma \in G_\QQ \}$ in
$\mathcal O_L^d$, with multiplication defined componentwise.
We claim that $\mathcal A$ is a subring of $\mathcal O_L^d$.
Since $\ell\geq5$, it contains the identity
$\mathbf{1}=(1,\ldots,1)=\frac12t(1)$.
For $X,Y\in\GL_2(L)$, the Cayley--Hamilton
theorem gives
\[
 Y+(\det Y)Y^{-1}=(\tr Y)I,\qquad
 (\tr X)(\tr Y)=\tr(XY)+(\det Y)\tr(XY^{-1}).
\]
Taking $X=\rho_i(\sigma)$ and $Y=\rho_i(\tau)$ and using
$\det\rho_i=\chi_\ell^{w_\ell-1}$ for all $i$, we obtain
\begin{equation}\label{eq:trace}
 t(\sigma)t(\tau)=t(\sigma\tau)
           +\chi_\ell(\tau)^{w_\ell-1}t(\sigma\tau^{-1}).
\end{equation}
This proves the claim, since $\chi_\ell(\tau)^{w_\ell-1}
\in\ZZ_\ell^\times$.

We have $(a_{f_i}(1))_{i=1}^d=\mathbf{1}$, and
\eqref{gal:frob} gives
$(a_{f_i}(p))_{i=1}^d=t(\Frob_p)$ for every prime $p\nmid6\ell$.
The Hecke recurrence \eqref{eq:goodrec} gives
\[
 a_{f_i}(p^{j+1})
 =a_{f_i}(p)a_{f_i}(p^j)-p^{w_\ell-1}a_{f_i}(p^{j-1})
 \qquad(j\geq1).
\]
Since multiplication in $\mathcal A$ is componentwise, it follows
by induction that
\[
 (a_{f_i}(p^j))_{i=1}^d\in\mathcal A
 \qquad(j\geq0).
\]
By the multiplicativity of the Fourier coefficients of each $f_i$,
we have
\[
 (a_{f_i}(n))_{i=1}^d\in\mathcal A
 \qquad\text{whenever }(n,6\ell)=1.
\]
Thus for the integer $n$ in the hypothesis there are
$\sigma_1,\ldots,\sigma_r\in G_\QQ$ and
$z_1,\ldots,z_r\in\ZZ_\ell$ such that
\[
 (a_{f_i}(n))_{i=1}^d=\sum_{j=1}^r z_j t(\sigma_j),\qquad
 a_h(n)=\sum_{j=1}^r z_j\mathcal T_h(\sigma_j).
\]

We next show that $\mathcal T_h(G_\QQ)\subseteq\mathcal O_L$.
Let $\sigma,\tau\in G_\QQ$ have conjugate images in
$\Gal(E_\ell/\QQ)$. Then
\[
 \tr\rho_i(\sigma)\equiv\tr\rho_i(\tau)\pmod{\ell^{r_\ell}}
 \qquad(1\leq i\leq d).
\]
It follows from \eqref{eq:den} that
\begin{equation}\label{eq:trprec}
       v_\ell\bigl(\mathcal T_h(\sigma)-\mathcal T_h(\tau)\bigr)
          \geq r_\ell-d_\ell=a_\ell .
\end{equation}
For any $\sigma\in G_\QQ$, the Chebotarev density theorem gives
a prime $p\nmid6\ell$ such that $\Frob_p|_{E_\ell}$ is conjugate
to $\sigma|_{E_\ell}$.
By \eqref{gal:frob} and \eqref{eq:trprec},
\[
 \mathcal T_h(\sigma)\equiv\mathcal T_h(\Frob_p)
             =a_h(p)\pmod{\ell^{a_\ell}}.
\]
Thus, noting that $a_h(p)\in\mathcal O_L$, we have
$\mathcal T_h(\sigma)\in\mathcal O_L$.

Since $a_h(n)=\sum_{j=1}^r z_j\mathcal T_h(\sigma_j)$ is a unit, $\mathcal{T}_h(\sigma_j)$ is a unit for some $j$.
Let $C$ be the conjugacy class of $\sigma_j|_{E_\ell}$ in
$\Gal(E_\ell/\QQ)$. For every prime $p\nmid6\ell$ such that
$\Frob_p|_{E_\ell}\in C$, we have by \eqref{gal:frob}
and \eqref{eq:trprec}
\[
 a_h(p)=\mathcal T_h(\Frob_p)
 \equiv\mathcal T_h(\sigma_j)\pmod{\ell^{a_\ell}}.
\]
Since $\mathcal T_h(\sigma_j)$ is a unit and $a_\ell\geq1$,
we prove that $a_h(p)$ is a unit.
\end{proof}

\subsection{Linear disjointness of the Galois extensions}\label{ss:disjoint}
The choice of the prime $q_0$ in Section~\ref{ss:q0} and of the
primes $Q$ in Section~\ref{sec:finish} involves congruence
conditions modulo~$23$. For every prime $p\ne23$, we have
\[
 \Frob_p(\zeta_{23})=\zeta_{23}^p.
\]
Thus these congruence conditions can be expressed in terms of
the restriction of Frobenius to $\QQ(\zeta_{23})$.

Recall from Section~\ref{ss:galois} that, for each prime
$\ell\mid M$, the field $E_\ell$ is the compositum of
$\QQ(\zeta_{\ell^{a_\ell}})$ and the fixed fields of
$\ker\rho_{i,r_\ell}$ for $1\leq i\leq d$.
In particular, if $23\mid M$, then $E_{23}$ contains $\QQ(\zeta_{23})$.
If $23\nmid M$, let $E_{23}=\QQ(\zeta_{23})$.
Let
\begin{equation}\label{eq:field}
 E=\QQ(\zeta_{24})\prod_{\ell\mid23M}E_\ell,
\end{equation}
where the product denotes the compositum. The following lemma shows that any choice of conjugacy classes
in $\Gal(\QQ(\zeta_{24})/\QQ)$ and in $\Gal(E_\ell/\QQ)$ for
each $\ell\mid23M$ determines a unique conjugacy class in
$\Gal(E/\QQ)$.
\begin{lemma}\label{lem:independence}
With the above notation, assume that $M>1$ is an integer relatively prime to $6$. Then the restriction map
\[
 \Gal(E/\QQ)\longrightarrow
 \Gal(\QQ(\zeta_{24})/\QQ)\times
           \prod_{\ell\mid23M}\Gal(E_\ell/\QQ)
\]
is an isomorphism.
\end{lemma}

\begin{proof}
Let
\[
 S=\{0\}\cup\{\ell:\ell\text{ is a prime divisor of }23M\},
 \qquad E_0=\QQ(\zeta_{24}).
\]
Let $G=\Gal(E/\QQ)$ and $\mathcal G_v=\Gal(E_v/\QQ)$ for $v\in S$.
By the definition of $E$ in \eqref{eq:field}, the restriction map
\[
 \iota\colon G\longrightarrow\prod_{v\in S}\mathcal G_v,\qquad
 \sigma\longmapsto(\sigma|_{E_v})_{v\in S}
\]
is injective. For each $v\in S$, let $\pi_v$ denote the
projection onto $\mathcal G_v$. Since $E_v/\QQ$ is Galois, the restriction
map $\pi_v\circ\iota\colon G\to\mathcal G_v$ is surjective.

We identify $\mathcal G_v$ with the subgroup of $\prod_{w\in S}\mathcal G_w$
whose coordinates other than the $v$th coordinate are trivial.
For each $v\in S$, let
\[
 \mathcal N_v=\iota^{-1}(\mathcal G_v)
 =\{\sigma\in G:\sigma|_{E_w}=1
                   \text{ for all }w\in S,\ w\ne v\}.
\]
Since each $\mathcal N_v$ is a normal subgroup of $G$, so is
\[
 \mathcal N=\prod_{v\in S}\mathcal N_v.
\]
We show that $\mathcal N=G$ by proving that $E^{\mathcal N}/\QQ$
is unramified at every finite prime.

For each prime $p$, let $I_p\subset G_\QQ$ be an inertia subgroup
at $p$. For a Galois extension $F/\QQ$ contained in $E$, let
\[
 I_p(F)=\operatorname{im}(I_p\to\Gal(F/\QQ)).
\]

Suppose first that $p\nmid6$. The cyclotomic extension
$E_0/\QQ$ is unramified at $p$. Moreover, for each prime
$\ell\mid23M$, the extension $E_\ell/\QQ$ is unramified
outside $2,3,\ell$.
Thus $I_p(E_v)$ is trivial for every $v\in S$ with $v\ne p$.
If $p\mid23M$, it follows that
\[
 \iota(I_p(E))\subseteq\mathcal G_p,
\]
and hence $I_p(E)\subseteq\mathcal N_p$.
If $p\nmid23M$, then $I_p(E)$ is trivial.
In either case, $I_p(E)\subseteq\mathcal N$.

It remains to consider $s=2$ or $3$.
We first show that $I_s(E_\ell)$ is an $\ell$-group for every
prime $\ell\mid23M$.
Since $s\nmid23M$, the cyclotomic extensions
$\QQ(\zeta_{23})/\QQ$ and $\QQ(\zeta_{\ell^{a_\ell}})/\QQ$
for all primes $\ell\mid M$ are unramified at $s$.
If $23\nmid M$, then $E_{23}=\QQ(\zeta_{23})$, and hence
$I_s(E_{23})$ is trivial.

Fix a prime $\ell\mid M$. For $1\leq i\leq d$ and $j\geq1$,
let $G_{i,j}$ be the image of $I_s$ under the reduction of
$\rho_i$ modulo $\mathfrak p_L^j$ with respect to the
$G_\QQ$-stable lattice chosen in Section~\ref{ss:galois}.

Since $\rho_i|_{I_s}$ is unipotent, every element of $G_{i,1}$
is of the form $I+X$ with $X^2=0$. Since the residue field
$\mathcal O_L/\mathfrak p_L$ has characteristic $\ell$, we have
\[
 (I+X)^\ell=I+\ell X=I.
\]
Thus $G_{i,1}$ is an $\ell$-group.

For each $j\geq1$, reduction modulo $\mathfrak p_L^j$ induces
a surjective homomorphism
\[
 G_{i,j+1}\longrightarrow G_{i,j}.
\]
Every element of its kernel is represented by $I+X$ with
$X\in\operatorname{Mat}_2(\mathfrak p_L^j)$.
Since $2j\geq j+1$, we have
\[
\begin{aligned}
 (I+X)(I+Y)
 &=I+X+Y+XY\\
 &\equiv I+X+Y\pmod{\mathfrak p_L^{j+1}}
\end{aligned}
\]
for all $X,Y\in\operatorname{Mat}_2(\mathfrak p_L^j)$.
Thus the map $I+X\mapsto X\bmod\mathfrak p_L^{j+1}$
embeds the kernel in the additive group
\[
 \operatorname{Mat}_2(\mathfrak p_L^j/\mathfrak p_L^{j+1}).
\]
Since $\mathfrak p_L^j/\mathfrak p_L^{j+1}$ is a
one-dimensional vector space over the residue field
$\mathcal O_L/\mathfrak p_L$, the kernel is an $\ell$-group.
It follows by induction that $G_{i,j}$ is an $\ell$-group
for every $j\geq1$.

Let $e_L$ be the ramification index of $L/\QQ_\ell$ and
let $\varpi_L$ be a uniformizer of $L$. Thus, it follows that
\[
 \ell^{r_\ell}\mathcal O_L
 =\varpi_L^{e_Lr_\ell}\mathcal O_L
 =\mathfrak p_L^{e_Lr_\ell}.
\]
Thus, by the definition of $\rho_{i,r_\ell}$ in
Section~\ref{ss:galois}, we have
\[
 \rho_{i,r_\ell}(I_s)=G_{i,e_Lr_\ell}.
\]
Hence $\rho_{i,r_\ell}(I_s)$ is an $\ell$-group for every $i$.

Since $I_s$ acts trivially on $\QQ(\zeta_{\ell^{a_\ell}})$,
the definition of $E_\ell$ in Section~\ref{ss:galois} gives
\[
 \sigma|_{E_\ell}=1
 \quad\Longleftrightarrow\quad
 \rho_{i,r_\ell}(\sigma)=I
 \quad\text{for all }1\leq i\leq d
\]
for every $\sigma\in I_s$. Hence the map
\[
\begin{aligned}
 I_s(E_\ell)
 &\longrightarrow\prod_{i=1}^d\rho_{i,r_\ell}(I_s),\\
 \sigma|_{E_\ell}
 &\longmapsto\bigl(\rho_{i,r_\ell}(\sigma)\bigr)_{i=1}^d
\end{aligned}
\]
is an injective homomorphism. Therefore $I_s(E_\ell)$ is an
$\ell$-group for every prime $\ell\mid23M$.

We now show that $I_s(E)\subseteq\mathcal N$.
Since
\[
 \#I_s(E_0)\mid [\QQ(\zeta_{24}):\QQ]=8
\]
and every prime divisor of $23M$ is at least $5$, the integers
$\#I_s(E_v)$ for $v\in S$ are pairwise relatively prime.
By the definition of $I_s(E_v)$, we have
\[
 \iota(I_s(E))\subseteq\prod_{v\in S}I_s(E_v),
 \qquad
 \pi_v(\iota(I_s(E)))=I_s(E_v)
 \quad(v\in S).
\]
The injectivity of $\iota$ gives
\[
 \#I_s(E)\mid\prod_{v\in S}\#I_s(E_v).
\]
On the other hand, the surjectivity of each projection gives
\[
 \#I_s(E_v)\mid\#I_s(E)
 \qquad(v\in S).
\]
Since the integers $\#I_s(E_v)$ are pairwise relatively prime,
we obtain
\[
 \prod_{v\in S}\#I_s(E_v)\mid\#I_s(E).
\]
Consequently,
\[
 \iota(I_s(E))=\prod_{v\in S}I_s(E_v).
\]

Let $\sigma\in I_s(E)$. By the preceding equality, for each
$v\in S$ there exists $\sigma_v\in I_s(E)$ such that
\[
 \sigma_v|_{E_w}=
 \begin{cases}
  \sigma|_{E_v} & \text{if }w=v,\\
  1            & \text{if }w\ne v.
 \end{cases}
\]
Thus $\sigma_v\in\mathcal N_v$ and
\[
 \iota(\sigma)=\prod_{v\in S}\iota(\sigma_v).
\]
Since $\iota$ is injective, we have
\[
 \sigma=\prod_{v\in S}\sigma_v\in\mathcal N.
\]
This proves that $I_s(E)\subseteq\mathcal N$ for $s=2,3$.

We proved that $I_p(E)\subseteq\mathcal N$ for every
finite prime $p$. Since $\mathcal N$ is normal in $G$,
the extension $E^{\mathcal N}/\QQ$ is Galois and unramified
at every finite prime. Minkowski's discriminant bound therefore
gives
\[
 E^{\mathcal N}=\QQ.
\]
It follows from the Galois correspondence that $\mathcal N=G$.

Finally, for each $v\in S$, we have
\[
 \mathcal G_v=\pi_v(\iota(G))=\pi_v(\iota(\mathcal N))=\pi_v(\iota(\mathcal N_v)),
\]
where the last equality follows from
$\pi_v(\iota(\mathcal N_w))=\{1\}$ for $w\ne v$.
Since $\iota(\mathcal N_v)\subseteq\mathcal G_v$, we have
$\iota(\mathcal N_v)=\mathcal G_v$. Thus,
\[
 \iota(G)=\prod_{v\in S}\mathcal G_v,
\]
which proves that $\iota$ is an isomorphism.
\end{proof}

\subsection{The choice of the prime \texorpdfstring{$q_0$}{q0}}\label{ss:q0}
Recall that for each prime $\ell\mid M$, there exists a positive integer
$m_\ell$ such that
\[
 (m_\ell,6\ell)=1,\qquad
 P(\ell^{j_\ell}m_\ell)\not\equiv0\pmod\ell.
\]
Here, $m_\ell$ may depend on $\ell$, and $m_\ell$
may be divisible by another prime divisor of $M$.
We now show that there exists a single prime $q_0\nmid6M$
such that
\[
 P(\ell^{j_\ell}q_0)\not\equiv0\pmod\ell
 \qquad\text{for every prime }\ell\mid M.
\]
By Lemma~\ref{lem:remove}, these simultaneous nonvanishing
conditions are equivalent to $(P(R^Bq_0),M)=1$.

\begin{proposition}\label{pr:common}
Assume that $M>1$ is an integer relatively prime to $6$. Then there is a prime $q_0\nmid6M$ such that
\[
        q_0\equiv1\pmod{24\cdot23} \text{ and } (P(R^Bq_0),M)=1 .
\]
\end{proposition}

\begin{proof}
For each $\ell\mid M$, the coefficient congruence \eqref{eq:hlj}
with $n=1$ and $j=j_\ell$ gives
\[
 a_{H_\ell}(1)\equiv P(\ell^{j_\ell})\pmod{\ell^{a_\ell}}.
\]
For any prime $q_0\nmid6M$ with $q_0\equiv1\pmod{24\cdot23}$,
we have $\eps(q_0)=\chi(q_0)=1$. By the definition of $\mathcal W_{q_0}$ in \eqref{eq:W}
and the formula \eqref{eq:hecke} for the action of
$T_{q_0}$ on Fourier coefficients,
\[
\begin{aligned}
 a_{H_\ell\act\mathcal W_{q_0}}(1)
 &=a_{H_\ell\act T_{q_0}}(1)-q_0^{\lambda_\ell-1}a_{H_\ell}(1)\\
 &=a_{H_\ell}(q_0)-q_0^{\lambda_\ell-1}a_{H_\ell}(1).
\end{aligned}
\]
Taking $m=q_0$ in \eqref{eq:bridge} and reducing modulo~$\ell$,
we obtain
\begin{equation}\label{eq:q0}
 P(R^Bq_0)\equiv
 a_{H_\ell}(q_0)-q_0^{\lambda_\ell-1}a_{H_\ell}(1)
 \pmod\ell.
\end{equation}
For each $\ell\mid M$, we choose a conjugacy class $C_\ell$ in
$\Gal(E_\ell/\QQ)$ such that the right-hand side of \eqref{eq:q0}
is nonzero modulo $\ell$ whenever $\Frob_{q_0}|_{E_\ell}\in C_\ell$.

Suppose first that $a_{H_\ell}(1)\not\equiv0\pmod\ell$.
Take $C_\ell=\{1\}$. In particular, when $23\mid M$,
Ono's congruence~\eqref{eq:ono} gives
\[
 a_{H_{23}}(1)\equiv P(23^B)\equiv5^B
 \not\equiv0\pmod{23},
\]
and hence $C_{23}=\{1\}$.
If $\Frob_{q_0}|_{E_\ell}=1$, then $q_0\equiv1\pmod\ell$,
since $\QQ(\zeta_\ell)\subseteq E_\ell$.
By the formula for $\tr\rho_i(\Frob_{q_0})$ in
\eqref{gal:frob} and the bound \eqref{eq:trprec}, we have
\[
 a_{H_\ell}(q_0)
 =\mathcal T_{H_\ell}(\Frob_{q_0})
 \equiv\mathcal T_{H_\ell}(1)
 =2a_{H_\ell}(1)\pmod\ell,
\]
where the last equality follows from $\tr\rho_i(1)=2$
and $a_{f_i}(1)=1$ for every $i$.
Since $q_0\equiv1\pmod\ell$, \eqref{eq:q0} gives
\[
 P(R^Bq_0)
 \equiv2a_{H_\ell}(1)-a_{H_\ell}(1)
 =a_{H_\ell}(1)\not\equiv0\pmod\ell.
\]

Suppose now that $a_{H_\ell}(1)\equiv0\pmod\ell$. Then, \eqref{eq:q0} reduces to
\[
 P(R^Bq_0)\equiv a_{H_\ell}(q_0)\pmod\ell.
\]

By \eqref{eq:localunit}, we have
\[
 (m_\ell,6\ell)=1,\qquad
 P(\ell^{j_\ell}m_\ell)\not\equiv0\pmod\ell.
\]
Since $\eps(m_\ell)=\pm1$, the M\"obius inversion formula
\eqref{eq:invert} in Lemma~\ref{lem:inversion} implies that
\[
 a_{H_\ell}(n)\not\equiv0\pmod\ell
\]
for some divisor $n$ of $m_\ell$.
Since $(m_\ell,6\ell)=1$, we have $(n,6\ell)=1$.
Moreover, $a_{H_\ell}(n)$ is an integer prime to $\ell$
and hence a unit in $\mathcal O_L$.

By Lemma~\ref{lem:detect}, there exists a conjugacy class
$C_\ell$ in $\Gal(E_\ell/\QQ)$ such that
\[
 a_{H_\ell}(q_0)\not\equiv0\pmod\ell
 \qquad\text{whenever }\Frob_{q_0}|_{E_\ell}\in C_\ell.
\]
By the choice of the conjugacy classes $C_\ell$, it suffices to
find a single prime $q_0\nmid6M$ satisfying
\[
 q_0\equiv1\pmod{24\cdot23}
 \quad\text{and}\quad
 \Frob_{q_0}|_{E_\ell}\in C_\ell
 \qquad\text{for every prime }\ell\mid M.
\]
For any prime $q\nmid6\cdot23$, the congruence
$q\equiv1\pmod{24\cdot23}$ holds if and only if
$\Frob_q$ acts trivially on both $\QQ(\zeta_{24})$
and $\QQ(\zeta_{23})$.

If $23\mid M$, then $\QQ(\zeta_{23})\subseteq E_{23}$,
and we have already chosen $C_{23}=\{1\}$.
If $23\nmid M$, then $E_{23}=\QQ(\zeta_{23})$
by definition. In this case, let $C_{23}=\{1\}$.

By Lemma~\ref{lem:independence}, the elements
$\sigma\in\Gal(E/\QQ)$ satisfying
\[
 \sigma|_{\QQ(\zeta_{24})}=1
 \quad\text{and}\quad
 \sigma|_{E_\ell}\in C_\ell
 \qquad\text{for every prime }\ell\mid23M
\]
form a single conjugacy class $C$ in $\Gal(E/\QQ)$.
By the Chebotarev density theorem, there exists a prime
$q_0\nmid6\cdot23M$ such that $\Frob_{q_0}|_E\in C$.

Since $q_0$ splits completely in both $\QQ(\zeta_{24})$
and $\QQ(\zeta_{23})$, we have
$q_0\equiv1\pmod{24\cdot23}$.
Moreover, $\Frob_{q_0}|_{E_\ell}\in C_\ell$ for every
prime $\ell\mid M$.
It follows from \eqref{eq:q0} and the choice of $C_\ell$ that
\[
 \ell\nmid P(R^Bq_0)
 \qquad\text{for every prime }\ell\mid M.
\]
Therefore, $(P(R^Bq_0),M)=1$.
\end{proof}

\section{Proof of Theorem~\ref{thm:main}}\label{sec:finish}

Let $M>1$ be an integer relatively prime to $6$.
We use the notation of Section~\ref{sec:unit}. In particular,
$M=23^\alpha M'$ with $23\nmid M'$.
Let $q_0$ be as in Proposition~\ref{pr:common}, so that
$(P(R^Bq_0),M)=1$.

We first show that there exists a prime $L_0\nmid6\cdot23Mq_0$
such that for every integer $e\geq0$,
\[
\begin{aligned}
 P(R^Bq_0L_0^e)&\equiv(2e+1)P(R^Bq_0)\pmod{M'},\\
 P(R^Bq_0L_0^e)&\equiv P(R^Bq_0)\pmod{23^\alpha}.
\end{aligned}
\]
Since $(2P(R^Bq_0),M')=1$, the values $P(R^Bq_0L_0^e)$
represent every residue class modulo $M'$ as $e$ varies
over the nonnegative integers.

If $\alpha>0$, we then fix $e$ and multiply $q_0L_0^e$
by a product of distinct primes to obtain any given residue
class modulo $23^\alpha$ without changing the value of $P$
modulo $M'$.

Finally, we obtain the lower bound in Theorem~\ref{thm:main}
by counting primes that split completely in $E$.
\subsection{Simultaneous Hecke congruences modulo prime powers}
We first establish simultaneous Hecke congruences modulo
prime powers for sets of primes of positive density.  Here, density means natural density relative
to the set of all primes.

\begin{proposition}\label{pr:action}
Let $M>1$ be an integer relatively prime to $6$.
Let $\alpha=v_{23}(M)$ and $M'=M/23^\alpha$.
For each prime $\ell\mid M$, let $a_\ell=v_\ell(M)$ and
let $H_\ell=h_{\ell,j_\ell}$ be as in Section~\ref{sec:unit}.

For each $u\in\ZZ_{23}^\times$, there exists a set
$\mathcal Q_u$ of positive density consisting of primes
$Q\nmid6\cdot23M$ such that
\begin{equation}\label{eq:Q}
 Q\equiv1\pmod{24M'},\qquad
 Q\equiv u\pmod{23^{\max\{1,\alpha\}}}
\end{equation}
and
\begin{align}
 H_\ell\act T_Q
 &\equiv2H_\ell\pmod{\ell^{a_\ell}}
 &&(\ell\mid M'),\label{eq:actother}\\
 H_{23}\act T_Q
 &\equiv(1+u^{-3})H_{23}\pmod{23^\alpha}
 &&(\alpha>0).\label{eq:act23}
\end{align}
Moreover, $\mathcal Q_1$ consists of all primes
$Q\nmid6\cdot23M$ that split completely in the field $E$
defined in \eqref{eq:field}.
\end{proposition}

\begin{proof}
Fix a place of $\ov\QQ$ above $23$. Let $G_{\QQ_{23}}$ and
$I_{23}$ denote the corresponding decomposition and inertia
subgroups of $G_\QQ$, respectively. By~\cite[Chapter~IV, \S4, Proposition~17 and Remark~1]{SerreLF}, the $23$-adic cyclotomic character satisfies
\[
 \chi_{23}(I_{23})=\ZZ_{23}^{\times}.
\]
For each $u\in\ZZ_{23}^{\times}$, let $\sigma_u\in I_{23}$
satisfy $\chi_{23}(\sigma_u)=u$ with $\sigma_1=1$.
Let $\mathcal Q_u$ be the set of primes
$Q\nmid6\cdot23M$ for which $\Frob_Q|_E$ is conjugate to
$\sigma_u|_E$ in $\Gal(E/\QQ)$. By the Chebotarev density theorem,
$\mathcal Q_u$ has positive density. For $u=1$, the Frobenius
condition is equivalent to complete splitting in $E$.

Let $Q\in\mathcal Q_u$ and put $\alpha_0=\max\{1,\alpha\}$.
By \eqref{eq:field}, $E$ contains $\QQ(\zeta_{24M'})$ and
$\QQ(\zeta_{23^{\alpha_0}})$. Since $\Frob_Q|_E$ and $\sigma_u|_E$
are conjugate, their restrictions to each of these abelian extensions
coincide. As $23\nmid24M'$, inertia at $23$ acts trivially on
$\zeta_{24M'}$. Thus
\[
 \zeta_{24M'}^Q=\sigma_u(\zeta_{24M'})=\zeta_{24M'},\qquad
 \zeta_{23^{\alpha_0}}^Q
     =\sigma_u(\zeta_{23^{\alpha_0}})=\zeta_{23^{\alpha_0}}^u,
\]
which proves \eqref{eq:Q}.

Fix a prime $\ell\mid M$.
Let $f_1,\ldots,f_d$ and $\Lambda$ be as in
Section~\ref{ss:coeff}, and let $\rho_i$ be the $\ell$-adic
Galois representation attached to $f_i$.
Since $\Frob_Q$ and $\sigma_u$ have conjugate images in
$\Gal(E_\ell/\QQ)$, the same argument as in the proof of
Lemma~\ref{lem:detect}, together with \eqref{gal:frob}, gives
\[
 a_{f_i}(Q)=\tr\rho_i(\Frob_Q)
 \equiv\tr\rho_i(\sigma_u)\pmod{\ell^{a_\ell+d_\ell}}
 \qquad(1\leq i\leq d).
\]

Let $h=\sum_{i=1}^d c_if_i\in\Lambda$.
Since $Q\nmid6$, we have
\[
 f_i\act T_Q=a_{f_i}(Q)f_i
 \qquad(1\leq i\leq d).
\]
It follows from \eqref{eq:transfer} that
\begin{equation}\label{eq:hecke-inertia}
 h\act T_Q
 \equiv\sum_{i=1}^d c_i\tr\rho_i(\sigma_u)f_i
 \pmod{\ell^{a_\ell}}.
\end{equation}

Suppose first that $\ell\mid M'$.
Since $23\nmid6\ell$, each $\rho_i$ is unramified at $23$.
As $\sigma_u\in I_{23}$, we have
\[
 \rho_i(\sigma_u)=I,\qquad
 \tr\rho_i(\sigma_u)=2
 \qquad(1\leq i\leq d).
\]
It follows from \eqref{eq:hecke-inertia} that
\[
 h\act T_Q
 \equiv2\sum_{i=1}^d c_if_i
 =2h\pmod{\ell^{a_\ell}}
\]
for every $h\in\Lambda$.
Since $H_\ell$ has integral Fourier coefficients,
$H_\ell\in\Lambda$. Taking $h=H_\ell$ proves
\eqref{eq:actother}.

Suppose now that $\alpha>0$ and let $\ell=23$.
Recall from Section~\ref{ss:period} that
\[
 h_{23}=\sum_{i=1}^d b_if_i,\qquad
 \beta_i=a_{f_i}(23).
\]
Since $j_{23}=B$ and $\eps(23)=1$, the definition of
$h_{23,B}$ in \eqref{eq:weights} and the congruence
\eqref{eq:ordinary} give
\[
 H_{23}
 =h_{23,B}=h_{23}\act T_{23}^B
 =\sum_{i=1}^d b_i\beta_i^Bf_i
 \equiv\sum_{v_{23}(\beta_i)=0}b_i\beta_i^Bf_i
 =h^{\ord}\pmod{23^\alpha}.
\]
Since $H_{23}\in\Lambda$, it follows that
$h^{\ord}\in\Lambda$ and
\[
 H_{23}-h^{\ord}\in23^\alpha\Lambda.
\]
As $T_Q$ preserves $\Lambda$, we have
\[
 H_{23}\act T_Q\equiv h^{\ord}\act T_Q
 \pmod{23^\alpha}.
\]

Let $f_i$ be a newform with $v_{23}(\beta_i)=0$.
Since $23\nmid6$ and $a_{f_i}(23)$ is a $23$-adic unit,
the theorem of Deligne and Mazur--Wiles
(see~\cite[Theorem~2.1.4]{Wiles}) implies that
$\rho_i|_{G_{\QQ_{23}}}$ has a one-dimensional unramified
quotient. Let $\psi_i$ denote the character of this quotient.
Since $\det\rho_i=\chi_{23}^{w_{23}-1}$ by
\eqref{gal:frob}, in a suitable basis we have
\[
 \rho_i|_{G_{\QQ_{23}}}=
 \begin{pmatrix}
  \chi_{23}^{w_{23}-1}\psi_i^{-1}& *\\
  0&\psi_i
 \end{pmatrix}.
\]
As $\psi_i$ is unramified and $\sigma_u\in I_{23}$, we have
$\psi_i(\sigma_u)=1$. Since $\chi_{23}(\sigma_u)=u$
and $w_{23}=2\lambda_{23}$, we obtain
\begin{equation}\label{eq:intrace}
\begin{aligned}
 \tr\rho_i(\sigma_u)
 &=\chi_{23}(\sigma_u)^{w_{23}-1}
   \psi_i(\sigma_u)^{-1}+\psi_i(\sigma_u)\\
 &=1+u^{w_{23}-1}\\
 &=1+u^{2\lambda_{23}-1}.
\end{aligned}
\end{equation}

Applying \eqref{eq:hecke-inertia} to $h^{\ord}$ and using
the formula \eqref{eq:intrace}, we obtain
\begin{align*}
 H_{23}\act T_Q
 &\equiv h^{\ord}\act T_Q\\
 &\equiv\sum_{v_{23}(\beta_i)=0}
    b_i\beta_i^B\tr\rho_i(\sigma_u)f_i\\
 &=(1+u^{2\lambda_{23}-1})
    \sum_{v_{23}(\beta_i)=0}b_i\beta_i^Bf_i\\
 &=(1+u^{2\lambda_{23}-1})h^{\ord}\\
 &\equiv(1+u^{2\lambda_{23}-1})H_{23}
    \pmod{23^\alpha}.
\end{align*}
By the divisibility condition in \eqref{eq:weights}, we have
\[
 \varphi(23^\alpha)\mid(\lambda_{23}+1).
\]
Since $u\in\ZZ_{23}^\times$, Euler's theorem gives
\[
 u^{\lambda_{23}+1}\equiv1\pmod{23^\alpha}.
\]
Consequently,
\[
 1+u^{2\lambda_{23}-1}
 =1+(u^{\lambda_{23}+1})^2u^{-3}
 \equiv1+u^{-3}\pmod{23^\alpha}.
\]
Thus
\[
 H_{23}\act T_Q\equiv(1+u^{-3})H_{23}
 \pmod{23^\alpha},
\]
which proves \eqref{eq:act23}.
\end{proof}
\subsection{Congruences for \texorpdfstring{$P(R^BmQ^e)$}{P(R\string^B m Q\string^e)}}
Let $u\in\ZZ_{23}^\times$ and let $\delta=\leg{u}{23}$,
where the Legendre symbol is evaluated at the reduction
of $u$ modulo~$23$. For each prime $\ell\mid M$, let $t,c,D\in\ZZ/\ell^{a_\ell}\ZZ$
be given by
\begin{equation}\label{eq:data}
\begin{array}{c|ccc}
 & t & c & D \\ \hline
 \ell\ne23 & 2 & \delta & 1 \\
 \ell=23 & 1+u^{-3} & \delta u^{-2} & u^{-3}
\end{array}.
\end{equation}
For $e\geq0$, define $C_e=C_e(\ell,u)$ by the recurrence
\begin{equation}\label{eq:rec}
 C_0=1,\qquad C_1=t-c,\qquad
 C_{e+1}=tC_e-DC_{e-1}\quad(e\geq1).
\end{equation}
Proving
\[
 H_\ell\act W_{Q,e}\equiv C_eH_\ell\pmod{\ell^{a_\ell}}
 \qquad(Q\in\mathcal Q_u,\ e\geq0),
\]
we get the following lemma.
\begin{lemma}\label{lem:multi}
Let $M>1$ be an integer relatively prime to $6$. Let $m$ be a positive integer relatively prime to $6\cdot23M$, and
$Q\in\mathcal Q_u$ be a prime not dividing $m$. Then for every
$e\geq0$ and every prime $\ell\mid M$,
\begin{equation}\label{eq:step}
          P(R^BmQ^e)\equiv C_e P(R^Bm)\pmod{\ell^{a_\ell}} .
\end{equation}
\end{lemma}

\begin{proof}
Fix $\ell\mid M$ and put $\lambda=\lambda_\ell$. By
Proposition~\ref{pr:action} and the definition of $t$ in
\eqref{eq:data}, we have $H_\ell\act T_Q\equiv tH_\ell\pmod{\ell^{a_\ell}}$. We claim that the
integers $c_Q$ and $D_Q$ defined in Section~\ref{ss:invert} satisfy
\[
 c_Q=\chi(Q)Q^{\lambda-1}\equiv c\pmod{\ell^{a_\ell}},
 \qquad D_Q=Q^{2\lambda-1}\equiv D\pmod{\ell^{a_\ell}}.
\]
By \eqref{eq:Q}, $\eps(Q)=1$ and $\chi(Q)=\delta$.
For $\ell\mid M'$, the claim follows from
$Q\equiv1\pmod{\ell^{a_\ell}}$.
For $\ell=23$, we have $Q\equiv u\pmod{23^\alpha}$ and
$Q^{\lambda+1}\equiv1\pmod{23^\alpha}$ by \eqref{eq:weights}, so
\begin{align*}
 Q^{\lambda-1}&=Q^{\lambda+1}Q^{-2}\equiv u^{-2}\pmod{23^\alpha},\\
 Q^{2\lambda-1}&=(Q^{\lambda+1})^2Q^{-3}\equiv u^{-3}\pmod{23^\alpha}.
\end{align*}

We now show by induction on $e$ that
\[
 H_\ell\act W_{Q,e}\equiv C_eH_\ell\pmod{\ell^{a_\ell}}.
\]
For $e=0$ this follows from $W_{Q,0}=1$. For $e=1$ we have
\[
 H_\ell\act W_{Q,1}=H_\ell\act T_Q-c_QH_\ell
 \equiv(t-c)H_\ell=C_1H_\ell\pmod{\ell^{a_\ell}}.
\]
Suppose that the congruence holds for $e$ and $e-1$, where $e\geq1$.
By \eqref{unit:W} and \eqref{eq:rec},
\begin{align*}
 H_\ell\act W_{Q,e+1}
 &=(H_\ell\act W_{Q,e})\act T_Q-D_Q(H_\ell\act W_{Q,e-1})\\
 &\equiv C_e(H_\ell\act T_Q)-DC_{e-1}H_\ell\\
 &\equiv(tC_e-DC_{e-1})H_\ell=C_{e+1}H_\ell\pmod{\ell^{a_\ell}}.
\end{align*}
This completes the induction.

Since $Q\nmid m$ and the Hecke operators commute, we have
$\mathcal W_{mQ^e}=W_{Q,e}\mathcal W_m$. Applying
\eqref{eq:bridge} to $mQ^e$ and $m$ and using $\eps(Q)=1$, we obtain
\begin{align*}
 \eps(m)P(R^B mQ^e)
 &\equiv a_{(H_\ell\act W_{Q,e})\act\mathcal W_m}(1)\\
 &\equiv C_e a_{H_\ell\act\mathcal W_m}(1)
 \equiv C_e\eps(m)P(R^Bm)\pmod{\ell^{a_\ell}}.
\end{align*}
Since $\eps(m)=\pm1$, we obtain \eqref{eq:step}.
\end{proof}

\subsection{Residue classes modulo \texorpdfstring{$M$}{M}}\label{ss:mult}
Recall that $M=23^\alpha M'$, where $\alpha=v_{23}(M)$
and $23\nmid M'$.
We apply Lemma~\ref{lem:multi} with $u=-1,2,13$ to vary the residues
of $P(R^Bm)$ modulo $M'$ and $23^\alpha$ independently.
The case $u=1$ is used to obtain the lower bound in
Theorem~\ref{thm:main}.

For fixed $u$ and $e$, let $C_e\bmod M'$ denote the unique
residue class modulo $M'$ whose reduction modulo $\ell^{a_\ell}$
is $C_e(\ell,u)$ for every prime $\ell\mid M'$.
If $\alpha>0$, we write $C_e\bmod 23^\alpha$ for $C_e(23,u)$.
The following table gives the values of $C_e$ modulo $M'$
and $23^\alpha$ for these choices of $u$.

\begin{equation}\label{eq:table}
\renewcommand{\arraystretch}{1.16}
\begin{array}{c|c|cc}
 u&e&C_e\bmod M'&C_e\bmod 23^\alpha\\ \hline
 -1&e\geq0&2e+1&1\\
 2&1&1&7/8\\
 13&1&1&23\cdot95/2197\\
 1&1&1&1
\end{array}
\end{equation}

Suppose first that $u=-1$. Since $23\equiv3\pmod4$, we have
$\delta=-1$. For every $\ell\mid M'$, \eqref{eq:rec} gives
\[
 C_0=1,\qquad C_1=3,\qquad C_{e+1}-C_e=C_e-C_{e-1}.
\]
Thus $C_e-C_{e-1}=2$ for all $e\geq1$, and hence $C_e=2e+1$.
If $\alpha>0$, then for $\ell=23$ we have $(t,c,D)=(0,-1,-1)$.
In this case $C_0=C_1=1$ and $C_{e+1}=C_{e-1}$, so $C_e=1$ for
all $e\geq0$.

Next suppose that $u\in\{2,13,1\}$. Since
$5^2\equiv2\pmod{23}$ and $6^2\equiv13\pmod{23}$, we have
$\delta=1$ in all three cases. For $\ell\mid M'$ we obtain
$C_1=2-1=1$. For $\ell=23$ and $\alpha>0$, we have
\[
              C_1=1+u^{-3}-u^{-2}
                   =\frac{u^3-u+1}{u^3}.
\]
Substituting $u=2,13,1$ into this expression gives the
last three rows of \eqref{eq:table}.

Let $\gamma=7/8$. We have
\[
 \gamma \equiv -2 \pmod{23}, \;\;
 \gamma^{11}\equiv-1\pmod{23}  \; \text{ and } \;
 \gamma^{22}\equiv162\not\equiv1\pmod{23^2}.
\]
Thus, the order of $\gamma$ modulo $23^2$ is $22\cdot23=\varphi(23^2)$. Let us note that if $p$ is an odd prime, then every primitive root
modulo $p^2$ is a primitive root modulo $p^a$ for every
$a\geq1$ (see~\cite[Theorem~10.6(a)]{Apostol}). Thus $\gamma$ generates $(\ZZ/23^a\ZZ)^\times$
for every $a\geq1$.

We are now ready to prove our main theorem.

\begin{proof}[Proof of Theorem~\ref{thm:main}]
The assertion is immediate when $M=1$.
We therefore assume that $M>1$ and fix an integer $r$.  We first show that there exists a positive integer $m$
such that
\begin{equation}\label{eq:mr}
 (m,6\cdot23M)=1,\qquad P(R^Bm)\equiv r\pmod M.
\end{equation}

Let $q_0\nmid6M$ be a prime satisfying
$q_0\equiv1\pmod{24\cdot23}$ and $(P(R^Bq_0),M)=1$.
Since $(2P(R^Bq_0),M')=1$, there exists a nonnegative
integer $e$ such that
\[
 (2e+1)P(R^Bq_0)\equiv r\pmod{M'}.
\]
Let $L_0\in\mathcal Q_{-1}$ be a prime distinct from $q_0$.
By Lemma~\ref{lem:multi} and the first row of \eqref{eq:table},
we obtain
\begin{equation}\label{eq:firstclass}
\begin{aligned}
 P(R^Bq_0L_0^e)&\equiv(2e+1)P(R^Bq_0)\equiv r\pmod{M'},\\
 P(R^Bq_0L_0^e)&\equiv P(R^Bq_0)\pmod{23^\alpha}.
\end{aligned}
\end{equation}
If $M=M'$, then $m=q_0L_0^e$ satisfies \eqref{eq:mr}.

Suppose now that $M\ne M'$, so that $\alpha>0$.
Let $\beta=95/2197\in\ZZ_{23}^\times$.
We claim that there exist nonnegative integers $v$ and $i$
such that
\begin{equation}\label{eq:factor}
 P(R^Bq_0)(23\beta)^v\gamma^i\equiv r\pmod{23^\alpha}.
\end{equation}
If $r\equiv0\pmod{23^\alpha}$, let $v=\alpha$ and $i=0$.
Otherwise, let $v=v_{23}(r)$ and $y=r/23^v$.
Since $\gamma=7/8$ generates $(\ZZ/23^{\alpha-v}\ZZ)^\times$
and $P(R^Bq_0)\beta^v$ is a $23$-adic unit, there exists
a nonnegative integer $i$ such that
\[
 P(R^Bq_0)\beta^v\gamma^i\equiv y\pmod{23^{\alpha-v}}.
\]
Multiplying both sides of this congruence by $23^v$, we obtain \eqref{eq:factor}.

By Proposition~\ref{pr:action}, both $\mathcal Q_{13}$ and
$\mathcal Q_2$ have positive density in the set of primes. Thus,
let $L_1,\ldots,L_v\in\mathcal Q_{13}$ and
$S_1,\ldots,S_i\in\mathcal Q_2$ be pairwise distinct primes
relatively prime to $q_0L_0$. Let
\[
       m=q_0 L_0^e\prod_{j=1}^v L_j\prod_{k=1}^i S_k.
\]
Then $(m,6\cdot23M)=1$. Since the primes $L_j$ and $S_k$ are
distinct and do not divide $q_0L_0$, we may apply Lemma~\ref{lem:multi}
successively with exponent one. By \eqref{eq:table} and
\eqref{eq:firstclass}, we obtain
\begin{align*}
 P(R^Bm)
 &\equiv P(R^Bq_0L_0^e)\equiv r\pmod{M'},\\
 P(R^Bm)
 &\equiv P(R^Bq_0L_0^e)(23\beta)^v\gamma^i\\
 &\equiv P(R^Bq_0)(23\beta)^v\gamma^i
 \equiv r\pmod{23^\alpha},
\end{align*}
where the last congruence is implied by  \eqref{eq:factor}.
The Chinese remainder theorem now gives $P(R^Bm)\equiv r\pmod M$.

Let $Q\in\mathcal Q_1$ be a prime with $Q\nmid m$.
Applying Lemma~\ref{lem:multi} to $m$ with $u=1$ and $e=1$,
we obtain from the last row of \eqref{eq:table} and
\eqref{eq:mr} that
\[
 P(R^BmQ)\equiv P(R^Bm)\equiv r\pmod M.
\]
Since $(R^BmQ,6)=1$, we have $(R^BmQ)^2\equiv1\pmod{24}$.
Thus
\[
 n_Q=\frac{23R^{2B}m^2Q^2+1}{24}
\]
is a positive integer satisfying $p(n_Q)\equiv r\pmod M$.
Distinct primes $Q$ give distinct integers $n_Q$, and
$n_Q\leq X$ if and only if
\[
 Q\leq Y_r(X):=\frac{1}{R^Bm}\sqrt{\frac{24X-1}{23}}.
\]
By Proposition~\ref{pr:action}, $\mathcal Q_1$ consists of the
primes $Q\nmid6\cdot23M$ which split completely in $E$.
Since only finitely many primes divide $m$, the Chebotarev
density theorem gives
\[
 \#\{Q\leq Y:Q\in\mathcal Q_1,\ Q\nmid m\}
 \sim\frac{1}{[E:\QQ]}\frac{Y}{\log Y}
 \qquad(Y\to\infty).
\]
Since
\[
 Y_r(X)\sim\frac{1}{R^Bm}\sqrt{\frac{24X}{23}}
 \qquad\text{and}\qquad
 \log Y_r(X)\sim\frac12\log X,
\]
it follows that
\begin{align*}
 \#\{1\leq n\leq X:p(n)\equiv r\pmod M\}
 &\geq\#\{Q\leq Y_r(X):Q\in\mathcal Q_1,\ Q\nmid m\}\\
 &\gg_{M,r}\frac{\sqrt X}{\log X}.
\end{align*}
Since there are only $M$ residue classes modulo $M$,
the implied constant depends only on $M$. This completes the proof.
\end{proof}

\section*{Acknowledgments}

The author thanks Yeong-Wook Kwon and Youngmin Lee for helpful
discussions on this topic and for their useful comments on an earlier
version of this paper. The author is also grateful to Duhyeon Kim
and Subong Lim, whose suggestions on the first arXiv version helped
improve the manuscript.

This paper grew out of the author's long-standing work on Newman's
conjecture (see, for example,~\cite{Choi,ChoiLee25}). By the end of
2025, before using AI tools to work on Proposition~\ref{pr:split},
the author had obtained a proof of Theorem~\ref{thm:main} conditional
on that proposition. The main remaining difficulty was to show that
the Shimura lift $g$ is nonzero modulo $\ell$. The nonvanishing of its
iterates under $U_\ell$ would then follow by adapting the filtration arguments
in the author's earlier work~\cite[(2.2) and Proposition~2.1]{Choi}.

The author formulated the research questions and objectives, devised
the overall strategy, and then used AI tools to assist in developing
the proofs and preparing the manuscript. More specifically, the
author's extensive mathematical discussions with GPT, Claude, and
Gemini centered on Proposition~\ref{pr:split} and helped resolve
technical difficulties in establishing the nonvanishing of $g$.
These discussions drew the author's attention to the Fourier
coefficient formula of S.~L\"obrich and
M.~Schwagenscheidt~\cite[(1.4) and Proposition~1.7]{LS} and to
Deuring's reduction theorem (see~\cite[pp.~1240--1241]{HMR}).
The author consulted the cited sources and used both results in the
proof. AI tools were also used to check computations and to assist
in drafting and proofreading the manuscript.

The author has verified all arguments, computations, and references.
The author takes full responsibility for the accuracy and integrity
of the mathematical content of this paper.

Finally, the author would like to add that the tools of our time
often made him feel as though he were in conversation with the many
mathematicians whose ideas have shaped this subject. He is deeply
grateful to these mathematicians.

\raggedbottom
\begingroup
\interlinepenalty=10000

\endgroup

\end{document}